\documentclass[letter,12pt]{amsart}

\usepackage[utf8]{inputenc}
\usepackage[T1]{fontenc}
\usepackage{booktabs}
\usepackage{amsmath, amssymb, amsthm}
\usepackage{mathtools}
\usepackage{bm}
\usepackage{dsfont}
\usepackage{graphicx}
\usepackage{tikz}
\usepackage{hyperref}
\usepackage[nameinlink, noabbrev]{cleveref}
\usepackage{tikz-cd}
\usepackage{geometry}
\usepackage[backend=biber,style=alphabetic,sorting=nyt]{biblatex}
\numberwithin{table}{section}
\theoremstyle{plain}
\newtheorem{theorem}{Theorem}[section]
\newtheorem{lemma}[theorem]{Lemma}
\newtheorem{proposition}[theorem]{Proposition}
\newtheorem{corollary}[theorem]{Corollary}

\newtheorem{problem}[theorem]{Problem}

\theoremstyle{definition}
\newtheorem{definition}[theorem]{Definition}

\newtheorem{remark}[theorem]{Remark}

\makeatletter
\renewcommand{\paragraph}{%
  \@startsection{paragraph}{4}{\z@}%
    {.5\linespacing\@plus.7\linespacing}%
    {-.5em}%
    {\normalfont\bfseries}}
\makeatother

\theoremstyle{remark}

\newcommand{\F}{\mathbb{F}}
\newcommand{\Z}{\mathbb{Z}}
\newcommand{\R}{\mathbb{R}}
\newcommand{\CFK}{\mathrm{CFK}}
\newcommand{\CFL}{\mathrm{CFL}}
\newcommand{\CF}{\mathrm{CF}}
\newcommand{\HF}{\mathrm{HF}}
\newcommand{\HFK}{\mathrm{HFK}}
\newcommand{\HFL}{\mathrm{HFL}}
\newcommand{\Wh}{\mathrm{Wh}}

\newcommand{\lk}{\operatorname{lk}}

\title[Exotic $\R^4$'s and Casson handles distinguish slice disks]{Exotic $\R^4$'s and Casson handles distinguish slice disks}
\author{Yuhui Chen}
\address{Department of Mathematics, The Chinese University of Hong Kong, Shatin, N.T., Hong Kong}
\email{yhchen@math.cuhk.edu.hk}

\begin{document}
\begin{abstract}

Attaching a Casson handle to a slice disk complement yields a smooth $4$-manifold that is homeomorphic to $\R^4$. Building on the work of Eli, Hom, and Lidman on single positive chain Casson handle, we introduce an infinite family of Casson handles and show that each Casson handle in this family distinguishes infinitely many exotic slice $\R^4$'s up to orientation-preserving diffeomorphism. This family is at least as large as all singly-rooted trees with signed, finite-depth, and finite-degree vertices. Our main tools are Gadgil's end Floer homology and the link Floer surgery formula.

\end{abstract}

\maketitle

\section{Introduction}

A surprising phenomenon in smooth manifold topology unique to four dimensions is the existence of exotic $\R^4$'s: smooth manifolds homeomorphic but not diffeomorphic to $\R^4$. These manifolds were first confirmed to exist in the 1980's as a consequence of the smooth failure (Donaldson \cite{Don83}) and topological success (Freedman \cite{Fre82}) of the h-cobordism theorem for $4$-manifolds. Shortly after their discovery there was a wave of progress \cite{Gom85,Tau87,DMF92,Gom93,BG96} towards the classification problem for exotic $\R^4$'s, but many elementary questions in this realm still remain open \cite{BG96,GS99,Tay97}.

We consider \emph{slice} $\R^4$'s, potentially exotic $\R^4$'s obtained by attaching a Casson handle to a slice disk complement and removing the remaining boundary. A natural question to ask is when this construction produces distinct exotic $\R^4$'s.

\begin{problem}[{\cite{DMF92,BG96,EHL26}}]\label{prob:slice}
Determine how the diffeomorphism type of a slice $\R^4$ depends on the choices of slice disk complement and Casson handle. In particular, for fixed Casson handle, distinguish the slice $\R^4$'s obtained by varying the slice disk complement.
\end{problem}

In the case that the Casson handle is fixed and the slice disk complement is varied, only one Casson handle to distinguish infinitely many diffeomorphism types of exotic $\R^4$ has been known. In \cite{EHL26}, Eli, Hom and Lidman found this Casson handle with a single positive double point at each stage by end Floer homology. Their work is what this paper builds on. We will introduce a family of Casson handles named \emph{crawling Casson handle} in~\ref{def:crawling}, each Casson handle in this family distinguishes infinitely many slice disk complements.

\begin{theorem}
\label{thm:main1}
Let $\mathit{CH}^{\mathrm{cr}}$ be a crawling Casson handle.  For a
nontrivial slice knot $K$ with slice disk $D$, let $\mathcal{R}(K)$ be the slice $\R^4$ obtained by attaching $\mathit{CH}^{\mathrm{cr}}$ to $(B^4,S^3)-\nu(D,K)$ and removing the boundary with the orientation induced by its
construction. Then:
\begin{enumerate}\renewcommand{\labelenumi}{(\arabic{enumi})}
  \item $\mathcal{R}(K)$ is an exotic $\R^4$.
  \item There exists an infinite family of nontrivial slice knots
  $\{K_n\}_{n\ge1}$ such that, there is no
  orientation-preserving diffeomorphism between
  \(\mathcal R(K_i)\) and \(\mathcal R(K_j)\) for \(i\ne j\).
\end{enumerate}
\end{theorem}

The family of crawling Casson handles is countably infinite, and is large enough that every singly-rooted tree with signed, finite-depth, and finite-degree vertices occurs as a subtree of some crawling Casson handle. While we focus on slice disks and Casson handles in the present paper, these constructions also yield more exotic phenomena for noncompact $4$-manifolds.

For the slice $\mathbb{R}^4$, it seems possible to combine the Floer homology theory in this paper and other smooth invariants to distinguish slice $\mathbb{R}^4$'s directly in terms of the
slice disks and Casson handles.

\subsection{Background and context}\label{sec:background}

Recall that \emph{ribbon} $\R^4$'s \cite{DMF92,BG96} are a subfamily of exotic $\R^4$'s which embed in the standard $\R^4_{std}$ and admit explicit Kirby diagrams. These exotic $\R^4$'s were initially found inside non-product h-cobordisms between closed $4$-manifolds, enveloping the non-product portion.
Ribbon $\R^4$'s admit a simple description: choose a ribbon disk complement in $B^4$, attach a $0$-framed Casson handle along the meridian of the deleted disk, and then delete the remaining boundary. Any manifold constructed this way is homeomorphic to $\R^4$ by Freedman's theorem that Casson handles are homeomorphic to open $2$-handles. This simple description has enabled the study of ribbon $\R^4$'s from various perspectives, including diffeomorphism groups \cite{Gom93}, Riemannian geometry \cite{CMM24}, and Floer homology \cite{Gad10}. However, the central problem of understanding how the choices of ribbon knot, disk, and Casson handle influence the diffeomorphism type of the ribbon $\R^4$ has seen limited progress since its introduction in the 1990s \cite{BG96,DMF92}.
Similarly one can define \emph{slice} $\R^4$'s and ask the same questions. The present article is concerned with this potentially larger class.

We summarize previous results below following \cite{EHL26}. Call a smooth manifold homeomorphic to $\R^4$ \emph{exotic} if it is not diffeomorphic to the standard $\R^4$.

\begin{enumerate}
\item[(1)] If we combine the unknot and its standard disk complement with any Casson handle, the result is the standard $\R^4$. This follows by an engulfing argument outlined in \cite{Fre82}. Gompf pointed out that the same holds for the unknot with any slice disk and any Casson handle \cite{Gom85}.

\item[(2)] Suppose $(W;X_1,X_2)$ is an h-cobordism between an exotic pair of closed $4$-manifolds.
De Michelis and Freedman \cite{DMF92} show that there exists a ribbon $\R^4$ $\mathcal{R}$ and a topologically trivial proper h-cobordism $(U;\mathcal{R}_0,\mathcal{R}_1)\subset(W;X_1,X_2)$ where $W\setminus U$ is a smooth product and $\mathcal{R}_0\cong \mathcal{R}_1\cong \mathcal{R}$. In general this $\mathcal{R}$ is made from a ribbon link complement.
In \cite{DMF92} it is shown that by varying the Casson handles and keeping the disk complement fixed, uncountably many distinct ribbon $\R^4$'s are obtained. This is shown by a cardinality argument, and in particular the explicit Casson handles giving different diffeomorphism types are not known.

\item[(3)] The ``simplest ribbon $\R^4$'' of Bi\v{z}aca--Gompf \cite{BG96}, obtained using a disk for the $(-3,-3,3)$-pretzel knot and the simplest Casson handle $\mathrm{CH}^{+}$, is exotic: while it is not known to explicitly appear in an h-cobordism in the required way, it is similar enough to another exotic $\R^4$ with this property to allow a similar proof of exoticness. Prior to \cite{EHL26}, this was the only known result distinguishing ribbon $\R^4$'s made from different ribbon disk complements.

\item[(4)] For any slice disk complement, there exists some Casson handle such that the resulting slice $\R^4$ is exotic. This result is due to Gadgil \cite{Gad10} using end Floer homology.
It follows from Gadgil's proof that any Casson handle chosen from a suitable subfamily of Stein Casson handles \cite{GS99} yields an exotic $\R^4$. This result does not distinguish between any of
these exotic $\R^4$'s.

\item[(5)] Eli, Hom, and Lidman \cite{EHL26} endow Gadgil's end Floer homology with a well-defined absolute $\mathbb{Q}$-grading. They use it to distinguish an infinite family of exotic $\R^4$'s built with the simplest Casson handle $\mathit{CH}^{+}$, i.e. $\mathit{CH}^{+}$ detecting infinitely many distinct slice disk complements.

\end{enumerate}

Regarding these previous results, early proofs of exoticness were indirect and only applicable to certain ribbon $\R^4$'s that arise in special situations.
Gadgil's end Floer homology \cite{Gad10} provided the first invariant able to detect when a general ribbon $\R^4$ is exotic. 
In \cite{EHL26}, the authors refine Gadgil's notion of admissible cobordism. They endow $\mathrm{HE}(\mathcal{R}, \mathfrak{s})$ with a well-defined absolute $\mathbb{Q}$-grading so that its maximal grading becomes a numerical invariant.
The key point is that the $2$-handle cobordism maps are injective on the maximal graded summand of $\HF_{\mathrm{red}}(S^3_0(Wh^i(K)))$, so this class persists to the direct limit.

\subsection{Overview of proof strategy}\label{subsec:overview}

Our proof is based on the argument from Eli, Hom and Lidman \cite{EHL26}. Fix a crawling Casson handle $\mathit{CH}^{\mathrm{cr}}$ with threshold $N$. By Lemma~\ref{lem:exhaustion}, the slice $\R^4$ built from a slice disk for $K$ admits a compact exhaustion whose boundary at stage $i\ge N$ is $S^3_{\mathbf 0}(\Wh^{i-N}(L))$, where $L$ is a boundary link. The end Floer homology of this exhaustion carries a class in absolute grading $b(K)-1$ by Proposition~\ref{prop:maxgrading}.

Next, we obtain upper bound of the Maslov grading support of end Floer homology. We use the link surgery formula of Manolescu--Ozsv\'ath \cite{MO10}. Applying Lidman's computation for triple linking numbers Lemma~\ref{lem:utorsion}, we bound the maximal grading of $\HF^+_{\mathrm{red}}$.

For the precise uniform upper bound, we use Zemke's bordered link formula, in which satelliting is box-tensoring with a positive Whitehead double pattern module. The positive Whitehead pattern is formal, determined by its $h$-function. So upper bound is computed by the hypercube $\mathbb E,\mathbb F,\mathbb J,\mathbb M$. We use homological perturbation theory to truncate the hypercube to a finite model Theorem~\ref{thm:linktrunc}. Then the uniform upper bound of maximal grading can be read off. This proves Theorem~\ref{thm:cflbound}, hence Theorem~\ref{thm:uniformbound}.

\subsection{Organization}\label{subsec:organization}

In section~\ref{sec:ch}, we describe the topological properties of crawling Casson handles and the exhaustion of a crawling slice $\R^4$. We recall end Floer homology with its absolute grading in section~\ref{sec:endfloer}. Section~\ref{sec:lfs} applies the link surgery formula. We introduce Zemke's bordered link formula and compute the Whitehead satellite hypercube in section~\ref{sec:borderedsec} and ~\ref{sec:truncsec}. 
Finally, we obtain the uniform grading bound in section~\ref{sec:bound}. We prove the main theorem and discuss the extension to positive Casson handles in section~\ref{sec:proofs}.

\subsection{Acknowledgements}
I am grateful to Zhongtao Wu, Zhechi Cheng and Shunyu Wan for fruitful conversations and continued support during my doctoral studies. I would like to thank Xiaohui Chen for introducing me to this interesting problem. 

\subsection{AI Disclosure}
The author discloses the use of Qwen4-Max in this research.
First, before preparing this paper, the author used AI tools to reproduce the Python code in \cite{CZZ24code}.
Second, the author used AI tools for grammar polishing.
Apart from these, all the proof ideas, computations, and literature search in this paper are due to the author. The author therefore takes full responsibility for the content of this paper.

\section{Casson handles and noncompact 4-manifolds}\label{sec:ch}

In this section, we recall some properties of Casson handles and their handle decompositions. Then we describe compact exhaustions of the slice $\R^4$'s.

\subsection{Casson handles}
We give a brief description of Casson handles and their handle decompositions, for more background
see \cite{Cas80,Fre82,GS99,Ben16,EHL26}. First we recall some facts about self-plumbed $2$-handles, which are the building blocks of Casson handles. Suppose $(k,\partial_- k)$ is a $2$-handle which has been self-plumbed finitely many times away from the attaching region. Here $\partial_- k$ denotes the image of the $2$-handle's attaching region under the plumbing quotient map. We also write $\partial_+ k:=\overline{\partial k\setminus\partial_- k}$ for the upper boundary of $k$. Let $D$ denote the image of the core disk
$D^2\times 0\subset D^2\times D^2$ under the plumbing operations, so $D\subset k$ is an immersed disk with finitely many double points; we call $C:=\partial D\subset\partial_- k$ the attaching circle of $k$. The plumbed handle $(k,\partial_- k)$ is determined up to diffeomorphism by the numbers of positive and negative double points of $D$. The attaching circle $C$ is framed so that attaching $k$ along a framed knot has the same effect on the intersection form as attaching an ordinary $2$-handle along the same framed knot. This amounts to twisting the product framing on $\partial D^2\times 0$ coming from $\partial D^2\times D^2$ by twice the signed number of self-plumbings. Each double point of the immersed core $D$ has a double point loop on $D$. We may isotope the double point loops to reside in $\partial_+ k$, disjointly from each other. These loops are framed so that attaching ordinary $2$-handles to $k$ along them yields $B^4$, where $C$ maps to a $0$-framed unknot in $S^3$.

A \emph{1-stage Casson tower} $(T_1,\partial_- T_1)$ is a self-plumbed $2$-handle $(k,\partial_- k)$. 

An \emph{$n$-stage Casson tower} $(T_n,\partial_- T_n)$ is obtained inductively by attaching self-plumbed $2$-handles to all of the double point loops of an $n-1$-stage Casson tower, using the framings we described.
A \emph{Casson handle} is an infinite Casson tower minus its upper boundary, described as follows.
Start with a $1$-stage tower $(T_1,\partial_- T_1)$ and attach self-plumbed $2$-handles to obtain a $2$-stage tower $T_2$, a $3$-stage tower $T_3$, and so on until we have a nested sequence
$T_1\subset T_2\subset T_3\subset\cdots$.
A \emph{Casson handle} $(\mathit{CH},\partial_- \mathit{CH})$ is the
infinite union of any sequence of $T_i$ constructed this way, minus all boundary except the interior of $\partial_- T_1$, which we denote $\partial_- \mathit{CH}$. To attach a Casson handle along a framed
knot, use the first-stage attaching circle $C\subset\partial_-\mathit{CH}$ with the framing coming from $T_1$.

Freedman's theorem \cite{Fre82} shows that any Casson handle $(\mathit{CH},\partial_- \mathit{CH})$ is homeomorphic rel boundary to an open $2$-handle $(D^2\times\R^2,\,S^1\times\R^2)$.
By Donaldson's theorem \cite{Don83} and the failure of the $h$-cobordism theorem in dimension $5$, it follows that not all Casson handles are diffeomorphic rel boundary to the open $2$-handle. It is not known whether this is true for all Casson handles.

\begin{figure}[ht]
  \centering
  \includegraphics[width=0.7\textwidth]{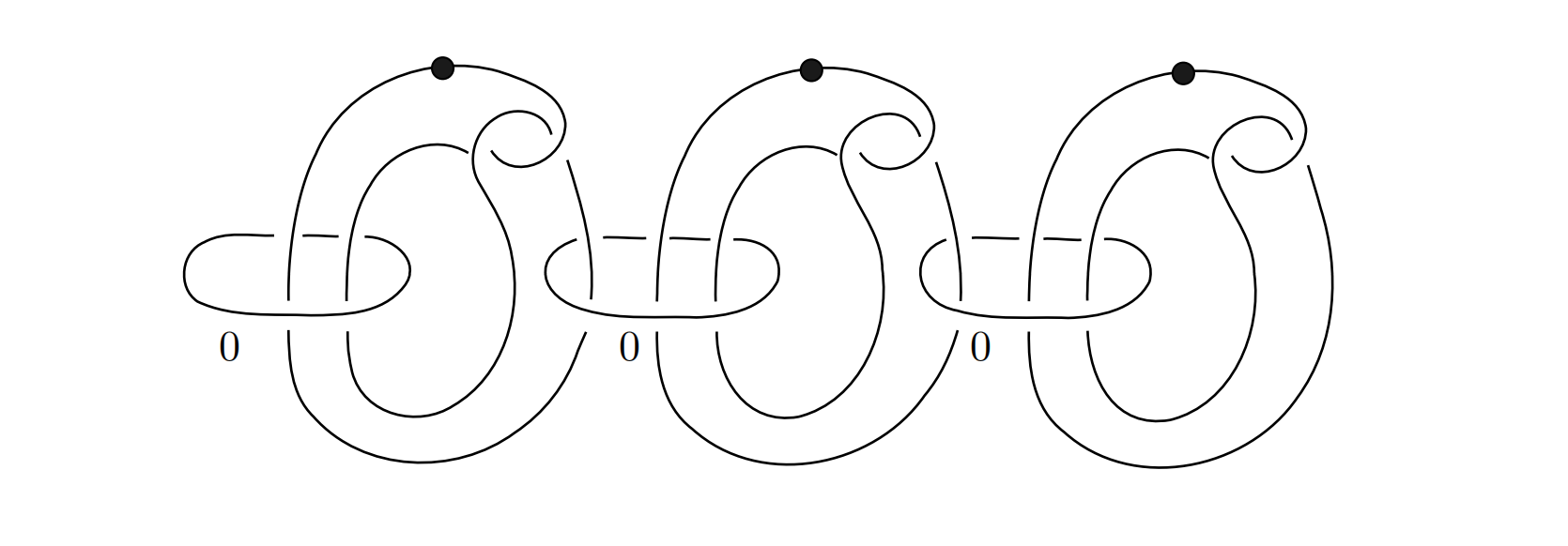}
  \caption{A $3$-stage Casson tower $T_3^+$ attached to $B^4$ along a $0$-framed unknot. The $0$-framed unknots are their attaching circles, and meridians of the dotted circles are their double point loops.}
  \label{fig-chplus}
\end{figure}

We remark that any finite number of self-plumbings with choice of signs is possible at any stage in a general Casson handle; any Casson handle is determined by a singly-rooted tree with signed, finite-degree vertices, and no finite branches. We say a Casson handle contains an \emph{infinite positive chain} (resp.\ \emph{infinite negative chain}) if its describing tree contains
an infinite linear chain, starting from the root vertex, with all positive (resp.\ negative) signs.
Figure~\ref{fig-chplus} is a Kirby diagram for a $3$-stage Casson tower attached to $B^4$ along a $0$-framed unknot, each stage having one positive double point.

\begin{figure}[ht]
  \centering
  \includegraphics[width=0.7\textwidth]{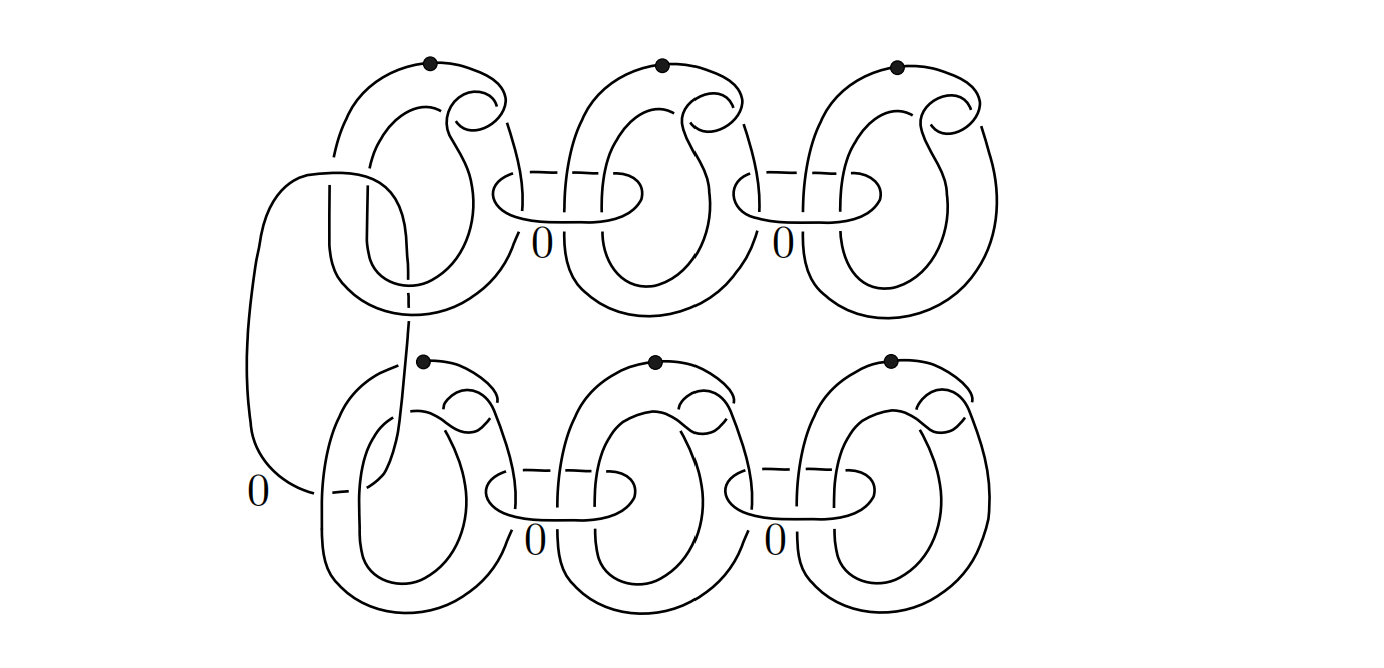}
  \caption{The Kirby diagram for the first three stages of $\mathrm{CH}$, with one infinite positive and one infinite negative chain.}
  \label{fig-chstar}
\end{figure}

Figure~\ref{fig-chstar} shows the first three stages of the Casson handle with one infinite positive chain and one infinite negative chain, attached to $B^4$ along a $0$-framed unknot.

The Casson handles used in this paper contain an infinite positive chain. Indeed, we allow them to be arbitrarily complicated in finite stages, but become infinite positive chains to the end.

\begin{definition}\label{def:crawling}
A \emph{crawling Casson handle} is a Casson handle $\mathit{CH}$ whose describing tree satisfies:
\begin{enumerate}\renewcommand{\labelenumi}{(\arabic{enumi})}
  \item $\mathit{CH}$ contains an infinite positive chain starting from the root.
  \item There is an integer $N\ge1$, such that beyond stage $N$ every leaf of the tree extends as an infinite positive chain.
  \item The first stage has exactly one positive double point.
\end{enumerate}
We write $\mathit{CH}^{\mathrm{cr}}$ for a crawling Casson handle and $T_i^{\mathrm{cr}}$ for its $i$-stage towers.
\end{definition}

\begin{remark}
    Attaching a crawling Casson handle to a slice disk complement of non-trivial slice knot $K$ is equivalent to attach a Casson handle satisfies (1) and (2) to $Wh^+(K)$, since the first stage \(T_1^+\) has exactly one positive double point for crawling Casson handle.
\end{remark}

The family of crawling Casson handles is countably infinite. Moreover, every singly-rooted tree with signed, finite-depth, and finite-degree vertices occurs as a subtree of the describing tree of some crawling Casson handle. Hence a crawling Casson handle can be arbitrarily complicated, with any signs and any branching before $N$. In particular, $\mathit{CH}^+$ in \cite{EHL26} is crawling with $N=1$.

\subsection{Exhaustions of slice $\R^4$'s and the boundary link}

Recall that slice $\R^4$'s are constructed by taking a slice disk complement in $B^4$, attaching a $0$-framed Casson handle along the meridian of the deleted disk, and deleting the remaining boundary.
Let $\mathcal{R}$ be constructed from the disk complement $X_0=B^4\setminus\nu(D)$ and a crawling handle $\mathit{CH}^{\mathrm{cr}}$. We describe a compact exhaustion of $\mathcal{R}$. Let $X_1$ denote $X_0$ union a collar of $\partial X_0$, union a copy of the first stage of $\mathit{CH}^{\mathrm{cr}}$ attached along the $0$-framed meridian of $D$.
Inductively, define $X_i$ to be $X_{i-1}$ union a collar of $\partial X_{i-1}$, union the next stage attached along the previous tower's double point loops.
By including the collars we ensure $\overline{X_i}\subset\operatorname{int}X_{i+1}$ for each $i$, and $X_i$ is a compact exhaustion of $\mathcal{R}$. We state some properties of this exhaustion that foreshadow the application of Heegaard Floer homology.

Let $D$ be a slice disk for a non-trivial slice knot $K$. Since at each stage before $N$, $D$ has been copied and added a single double point, we can find $Wh^i(D)$ with positive or negative Whitehead double. As the definition of crawling Casson handle, for $i\ge N$ no new branching occurs and each branch adds a single positive double point per stage.

Meanwhile, by applying Kirby calculus, we can cancel the $1$-handle and $2$-handle in pairs at each stage. Assume that in $N$-stage the describing tree has $n$-leaves, we can cancel handles to an $n$-handle Kirby diagram. We write $L=\bigsqcup_{j=1}^{n}K_j$ for the link corresponding to this Kirby diagram for $n$-stage. Since no new branching occurs and each branch adds a single positive double point per stage when $i\ge N$, we can describe the boundary 3-manifold as $\mathbf{0}$-surgery on $Wh^{+,i-N}(L)$.

\begin{figure}[ht]
  \centering
  \includegraphics[width=0.7\textwidth]{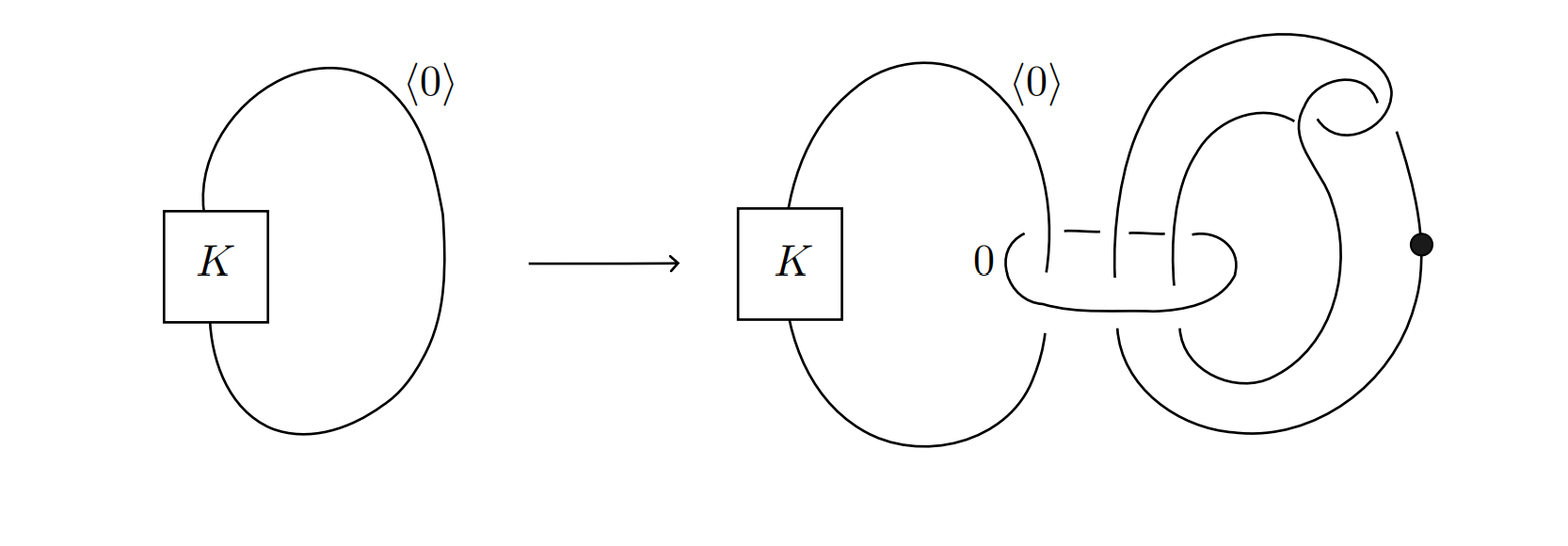}
  \caption{The $1$- and $2$-handle cobordism $S^3_\mathbf{0}(\Wh^{i}(L))\to S^3_\mathbf{0}(\Wh^{i+1}(L))$. We only show the cobordism for one component.}
  \label{fig-cobord}
\end{figure}

\begin{lemma}\label{lem:exhaustion}
Let the $X_i$ be as above and $i\ge N$. Then:
\begin{enumerate}\renewcommand{\labelenumi}{(\arabic{enumi})}
   \item $X_i\cong B^4\setminus\nu\bigl(\bigsqcup_{j=1}^{n}\Wh^{i}(D_j)\bigr)$ and $\partial X_i\cong S^3_\mathbf{0}(\Wh^{+,{i-N}}(L))$, where $D_j$ are copies of $D$.
  \item $X_{i+1}\setminus\operatorname{int}X_i$ is a cobordism from $S^3_\mathbf{0}(\Wh^{+,{i-N}}(L))$ to $S^3_\mathbf{0}(\Wh^{+,{i+1-N}}(L))$ consisting of one $1$-handle and one $2$-handle per component, attached as in Figure~\ref{fig-cobord} with each $K_j$ replaced by $\Wh^{+,{i-N}}(K_j)$.
\end{enumerate}
\end{lemma}
\begin{proof}
(1): By Kirby calculus we simplify the Casson tower by handle slides and cancellations, componentwise over the meridians of $D$ as \cite[Lemma 2.1]{EHL26}. When $i\ge N$ each branch is a positive chain, so this collapses $X_i$ to the disk complement $X_N$ with a copy of $T_{i-N+1}^+$ attached along the $0$-framed meridians of the $D_j$, where the dotted circle of $T_{i-N+1}^+$ has been positively Whitehead doubled $i-N$ times. Since this dotted circle represents the $i$-th Whitehead double of a disk $D_j'\subset X_N$, $X_i$ is the union of $X_N$ and a $2$-handle $h$ attached along a $0$-framed meridian of $D_j$, minus the disk $\Wh^{i}(D_j')$. We may isotope $D_j'$ into a parallel copy of $D_j$ inside a collar of $\partial X_N$. This isotopy turns $\Wh^{i}(D_j')$ into a copy of $\Wh^{i}(D_j)$. Deleting $\Wh^{i}(D_j)$ and using $h$ to fill the deleted disk $D_j$, componentwise over $j$, gives $X_i\cong B^4\setminus\nu(\Wh^{i}(D_j))$. The assertion about boundaries follows from the fact that the boundary of the complement of the link is $\mathbf{0}$-surgery on $\Wh^{+,{i-N}}(L)$.

(2): By the collapsing step of part (1) above, the meridian $\mu$ of the $i$-th stage double point loop in $X_i$ is isotopic to a meridian of the deleted disk $\Wh^{i}(D_j)$. After isotoping towards the boundary, $\mu$ is isotopic to a meridian of the knot $\Wh^{+,{i-N}}(K_j)$ being surgered. By the definition of $X_{i+1}$, the desired cobordism is obtained as in Figure~\ref{fig-cobord}, componentwise, with $K_j$ replaced by $\Wh^{+,{i-N}}(K_j)$.
\end{proof}

At each $i$-stage the handle attachment produces a boundary $\partial X_i\cong S^3_\mathbf{0}(L_i)$, and the components of $L_i$ are $\Wh^{i}(K_j)$. It is not hard to see that each $L_i$ is a boundary link, since all the operators are branching and Whitehead doubling, which do not make the Seifert surfaces of component intersect, see \cite{Fre82,Fre85}.

\begin{lemma}\label{lem:boundarylink}
For crawling Casson handle and $i\ge N$, the boundary $\partial X_i\cong S^3_\mathbf{0}(\Wh^{+,i-N}(L))$ of Lemma~\ref{lem:exhaustion} is $\mathbf{0}$-surgery on a boundary link. Moreover, each component has genus $1$.
\end{lemma}

Now we consider triple linking numbers of a link, which is useful in link Floer surgery formula. For an ordered $n$-component link $L$, write $\overline{\mu}_L(I)$ for the Milnor $\overline{\mu}$-invariant indexed by a multi-index $I=i_1 i_2\cdots i_k$ with $1\le i_j\le n$. Its \emph{length} is $|I|=k$. For a $3$-component sublink whose pairwise linking numbers vanish, the triple linking number is $\overline{\mu}_L(jkl)$.

\begin{lemma}\label{lem:milnor}
Let $L$ be a boundary link, for every $i\ge1$ and every multi-index $I$ with $|I|=3$, $\overline{\mu}_{\Wh^+(L)}(I)=0$.
\end{lemma}
\begin{proof}
By \cite[Theorem 1.1]{MY07}, if all Milnor invariants of a link $L$ of length $\le k$ vanish for $k\ge2$, then all Milnor invariants of $\Wh^+(L)$ of length $\le 2k+1$ vanish. For $L$ is a boundary link, the length-$1$ and length-$2$ Milnor invariants vanish, so $k=2$ gives that $\Wh^+(L)$ has all Milnor invariants of length $\le 3$ zero. 
\end{proof}

\begin{remark}
    Indeed, if $\Wh^{i-1}(L)$ has all Milnor invariants of length $\le 3$ vanish, then $\Wh^{i}(L)$ has all Milnor invariants of length $\le 7$ zero by \cite[Theorem 1.1]{MY07}.
\end{remark}

\section{End Floer homology}\label{sec:endfloer}

In this section, we briefly recall Gadgil's end Floer homology \cite{Gad10} and the refinement of \cite{EHL26}. The most useful property for our proof is that the injectivity of the cobordism map. For crawling Casson handle $\mathit{CH}^{\mathrm{cr}}$, the injectivity of the cobordism map over specific grading induce $\mathrm{HE}(\mathcal{R},\mathbf{s})$ is nonvanishing.

\subsection{Admissible exhaustions and the absolute grading}
Let $X$ be an open $4$-manifold with one end, and let $X_1\subset X_2\subset\cdots$ be an exhaustion of $X$ by compact manifolds with $X_i\subset\operatorname{int}X_{i+1}$ and connected boundary. Write $Y_i=\partial X_i$ and, for $i<j$, $W_{ij}=X_j\setminus\operatorname{int}X_i$. A cobordism $W_{ij}$ from $Y_i$ to $Y_j$ is \emph{admissible} if the inclusion-induced map $H_1(W_{ij})\to H_1(Y_j)$ is surjective. Admissibility guarantees that $\mathrm{Spin}^c$ structures on $W_{ij}$ and $W_{jk}$ uniquely determine one on $W_{ik}=W_{ij}\cup W_{jk}$ restricting to the given ones \cite{Gad10}. An exhaustion is admissible if each $W_{ij}$ is; throughout we assume all exhaustions admissible.

An \emph{asymptotic $\mathrm{Spin}^c$ structure} $\mathfrak{s}$ on $X$ is a $\mathrm{Spin}^c$ structure on $X\setminus X'$ for a compact $X'\subset X$, with two such identified when they agree
outside a larger compact set.

\begin{theorem}[{\cite[Theorem 1.4]{Gad10}}]\label{thm:he}
Given an asymptotic $\mathrm{Spin}^c$ structure $\mathfrak{s}$ on $X$, there is an invariant
\[
  \mathrm{HE}(X,\mathfrak{s})=\varinjlim \HF_{\mathrm{red}}(Y_i,\mathfrak{s}|_{Y_i}),
\]
the direct limit under the maps induced by the cobordisms $W_{ij}$, independent of the choice of admissible exhaustion.
\end{theorem}

Gadgil's invariant carries no grading, since the cobordism maps induced by $W_{ij}$ have a grading
shift in general. We therefore impose:

\begin{definition}\label{def:gradingadm}
An admissible exhaustion $\{X_i\}$ is \emph{grading admissible} if $b_2(X_i)=b_3(X_i)=0$ for all $i$.
\end{definition}

Write $\HF^{+}(Y_i,\mathfrak{s}|_{Y_i})[n]$ for the grading shifted up by $n$. We shift the grading on $\HF^{+}(Y_i)$ by $-b_1(Y_i)/2$.

\begin{theorem}[{\cite[Theorem 3.3]{EHL26}}]\label{thm:absgrading}
If $X$ admits a grading admissible exhaustion and $\mathfrak{s}$ is asymptotic, then
\[
  \mathrm{HE}(X,\mathfrak{s})=\varinjlim \HF_{\mathrm{red}}(Y_i,\mathfrak{s}|_{Y_i})[-b_1(Y_i)/2]
\]
carries an absolute $\mathbb{Q}$-grading independent of the choice of grading admissible exhaustion.
\end{theorem}

\begin{remark}
Working over $\F$, no choice of signs is needed to form the direct system \cite{EHL26}. Since direct limits are unchanged by passing to subsequences and every neighborhood of the end contains a subsequence of the $Y_i$, the absolutely graded $\mathrm{HE}(X,\mathfrak{s})$ is a diffeomorphism invariant of the end of $X$.
\end{remark}

The grading shift is controlled by the following two statements.

\begin{proposition}[{\cite[Proposition 3.6]{EHL26}}]\label{prop:shift}
For a grading admissible exhaustion and $x\in\HF^{+}(Y_i,\mathfrak{s}|_{Y_i})$ homogeneous,
\[
  gr\bigl(F_{W_{ij},\mathfrak{s}|_{W_{ij}}}(x)\bigr)-gr(x)=\frac{b_1(Y_j)-b_1(Y_i)}{2}.
\]
\end{proposition}

\begin{lemma}[{\cite[Lemma 3.7]{EHL26}}]\label{lem:b1}
For a grading admissible exhaustion, $b_1(X_i)=b_1(Y_i)$.
\end{lemma}

For the crawling slice $\R^4$'s of Lemma~\ref{lem:exhaustion}, the exhaustion is grading admissible ($X_i=B^4\setminus\nu\bigl(\bigsqcup_j\Wh^{i}(D_j)\bigr)$ has $b_2=b_3=0$), and $Y_i=S^3_\mathbf{0}(\Wh^{i-N}(L))$ has $H_1\cong\Z^{n}$, so $b_1(Y_i)=n$ and the absolute grading is the shift $[-n/2]$. 

\subsection{Cobordism maps for crawling Casson handles}
Each cobordism $W_{i,i+1}$ consists of a $1$- and a $2$-handle per component. The cobordism map is computed via the surgery exact triangle. For Casson handle contains a single positive chain, the cobordism map is injective on one grading. The reason is, we can always cap off the other branches, then the injectivity of the cobordism map comes from the injectivity of the cobordism map for $CH^+$. Combining Theorem~\ref{thm:absgrading}, Proposition~\ref{prop:shift} and Lemma~\ref{lem:b1}, we have the following proposition.

\begin{proposition}[\cite{EHL26}]\label{prop:maxgrading}
Let $K$ be a positive Whitehead double of a nontrivial slice knot $K_0$ and $\mathcal{R}$ the slice $\R^4$ built from its disk complement and a Casson handle $\mathit{CH}$. If $\mathit{CH}$ contains an infinite positive chain, then for $b(K_0)=\max\{m\mid\widehat{\HFK}_{\mathrm{red},m}(K_0)\neq0\}-1$, the group $\mathrm{HE}(\mathcal{R},\mathfrak{s})$ contains a nonzero element in grading $b(K_0)-1$.
\end{proposition}

\begin{remark}
For a slice $\R^4$ built from a crawling Casson handle $CH^{cr}$ and a slice disk for a nontrivial slice knot $K_s$, removing the first stage and applying Proposition~\ref{prop:maxgrading} with $K_0=K_s$ gives a nonzero element of $\mathrm{HE}(\mathcal{R},\mathfrak{s})$ in grading $b(K_s)-1$.
\end{remark}

By Proposition~\ref{prop:maxgrading}, the end Floer homology of a crawling $\R^4$ is nonzero in a specific grading. If the support of $\mathrm{HE}(\mathcal{R},\mathbf{s})$ is bounded from above, then we may fix the crawling Casson handle and distinguish infinitely many slice disks. We therefore claim the following theorem.

\begin{theorem}\label{thm:uniformbound}
Let $K$ be a non-trivial slice knot, $\mathit{CH}^{\mathrm{cr}}$ be a crawling Casson handle with threshold $N$, and let $L$ be an $n$-component boundary link where $Y_i=\partial X_i=S^3_\mathbf{0}(\Wh^{i-N}(L))$ for $i> N$ as in Lemma~\ref{lem:exhaustion}. Then there is a constant $P(L)$, independent of $i$, such that the highest grading of $\HF^-_{\mathrm{red}}(Y_i,\mathfrak{s}|_{Y_i})[-n/2]$ is at most $P(L)$.
\end{theorem}

\section{Link Floer surgery formula}\label{sec:lfs}

We assume the reader is familiar with Heegaard Floer homology \cite{OS04b,OS03a,OS04a,Ras03,OS08a,OS08b,MO10}. We will briefly recall the link surgery formula in this section. Throughout this paper, we deal with link Floer modules over $\F=\Z/2\Z$.

\subsection{Link Floer homology}\label{sec:linkfloer}
We recall the link Floer complex, see \cite{OS08b}.

Let $L=\bigsqcup_{j=1}^{n}K_j\subset S^3$ be an oriented link. We can choose a multi-pointed Heegaard diagram for $S^3$ in which each component $L_i$ is recorded by a pair of basepoints $(w_i,z_i)$. The \emph{link Floer complex} $\CFL^-(L)$ is a free, finitely generated multi-filtered complex over $\F[U_1,\dots,U_n]$, whose filtered chain homotopy type is an invariant of $L$ \cite{OS08b}. The generator in link Floer complex carries a Maslov grading and an $n$-tuple Alexander grading $\mathbf{a}=(a_1,\dots,a_n)\in\mathbb{H}(L)\subset\prod_{i=1}^n(\Z+\frac{1}{2}lk(L_i,L-L_i))$. The variable $U_i$ lowers Alexander grading $a_i$ by one and the Maslov grading by two. As an $\F$-vector space, $\CFL^-(L)=\bigoplus_{\mathbf{a}\in\mathbb{H}(L)}\CFL^-(L,\mathbf{a})$. For $n=1$, this is the knot Floer complex $\CFK^-(K)$ of \cite{OS08a,Ras03}.

There are various versions of link Floer homology. All of them can be obtained from $\CFL^-(L)$ by operations on the variables $U_i$. Firstly, the \emph{minus} version is $\HFL^-(L)=H_*(\CFL^-(L))$, which is a multifiltered $\F[U_1,\dots,U_n]$-module. If we set all $U_i=0$, then we obtain $\widehat{\CFL}(L)=\CFL^-(L)/(U_1,\dots,U_n)$ and the \emph{hat} version $\widehat{\HFL}(L)=H_*(\widehat{\CFL}(L))$. The simplest version is the \emph{infinity} version, as $\CFL^\infty(L)=\CFL^-(L)\otimes_{\F[U_i]}\F[U_i,U_i^{-1}]$ and  $\HFL^\infty(L)=H_*(\CFL^\infty(L))$. In particular, setting only some $U_i=0$ yields the complexes of sublinks since we ignore the contribution from these sublinks.

\subsection{The link surgery formula for homologically split links}\label{sec:surgeryformula}
Manolescu and Ozsv\'ath \cite[Theorem 1.1]{MO10} introduce the integral Floer surgeries formula on an oriented link $L\subset S^3$. They consider the \emph{complete system of hyperboxes} $\mathcal{H}$ as the input data for the surgery complex $\mathcal{C}^-(\mathcal{H},\Lambda)$, which comes from chain complexes for the link Floer homology of $L$ and all its sublinks, together with chain maps between them. They proved that $\mathcal{C}^-(\mathcal{H},\Lambda)$ is an infinite product of hypercubes, whose homology is the Heegaard Floer homology of the surgery manifold. 

In this subsection, we recall what we need and then specialize $\mathcal{C}^-(\mathcal{H},\Lambda)$ to $\mathbf{0}$-surgery on link $L$ with vanishing pairwise linking numbers, i.e. homologically split links.

For $\mathbf{s}\in\mathbb{H}(L)$, the link $L$ induces an Alexander filtration on $\CF^-(S^3)$ indexed by $\mathbb{H}(L)$. The \emph{generalized Heegaard Floer complex} $\mathfrak{A}^-(L,\mathbf{s})$ is the subcomplex of Alexander filtration level $\mathbf{a}\le\mathbf{s}$. For a sublink $L_I$ we write $\mathfrak{A}^-(L_I,\mathbf{s}_I)$ for the analogous generalized Heegaard Floer complex of $L_I$. $\mathfrak{A}^-(L,\mathbf{s})$'s homology consists of a free $\F[U]$ summand, called the \emph{tower}, together with a finite-dimensional $U$-torsion summand \cite{MO10,GLLM23}:
\begin{equation}\label{eq:Asplit}
  H_*(\mathfrak{A}^-(L,\mathbf{s}))=\F[U]\oplus\mathfrak{A}^-_{\mathrm{tor}}(L,\mathbf{s}),
\end{equation}
the same as generalized Heegaard Floer complex of $L_I$.

These complexes are obtained from $\CFL^-(L)$ by identifying all variables $U_i$ with a single $U$ and consider the subcomplex of Alexander filtration level $\mathbf{a}\le\mathbf{s}$.

\begin{remark}
    Indeed, we consider the \emph{link-minimal Heegaard Floer diagram} (that is, it has only one $w$ and one $z$ basepoint on each link component) to simplify our argument. For link-minimal diagram, $\mathfrak{A}^-(L,\mathbf{s})$ are made of free modules. However, for the general link diagram, $\mathfrak{A}^-(L,\mathbf{s})$ is actually the resolution of the original object. We will apply the same notation and refer the reader to \cite[Section 9, Section 13]{MO10}.
\end{remark}

Now we consider $\mathbf{0}$-surgery on \emph{homologically split link} $L$, i.e.\ all pairwise linking numbers vanish. In this case the infinite product of hypercubes in the surgery formula collapses to a cube $\epsilon\in\{0,1\}^n$, since the linking matrix $\Lambda=\mathbf{0}$. There is one complex $\mathfrak{A}^-(L_I,\mathbf{s}_I)$ for the sublink $L_I$ indexed by $I\subset\{1,\dots,n\}$ at each vertex of cube $\epsilon\in\{0,1\}^n$ \cite{Lid10,GLLM23}. Moreover, filtering this cube by the length of chain maps yields a spectral sequence, whose $E_1$ page is the direct sum of the homologies of the vertex complexes.

\begin{proposition}[\cite{MO10,Lid10,GLLM23}]\label{prop:surgeryss}
Let $L$ be a homologically split $n$-component link and $\mathbf{s}$ is the unique torsion $\mathrm{Spin}^c$ structure on $S^3_\mathbf{0}(L)$. There is a spectral sequence, filtering as above, with associated graded.
\[
  E_1=\bigoplus_{I\subset\{1,\dots,n\}}H_*(\mathfrak{A}^-(L_I,\mathbf{s}_I))
  \text{ and }E_\infty=\HF^-(S^3_\mathbf{0}(L),\mathbf{s}),
\]
each $E_1$ summand splits as in \eqref{eq:Asplit} into a free tower $\F[U]$ and the $U$-torsion $\mathfrak{A}^-_{\mathrm{tor}}(L_I,\mathbf{s}_I)$. In particular, the $U$-localization of this spectral sequence converges to $\HF^\infty(S^3_\mathbf{0}(L),\mathbf{s})$ with absolute grading. 
\end{proposition}

\begin{figure}[ht]
  \centering
  \includegraphics[width=0.75\textwidth]{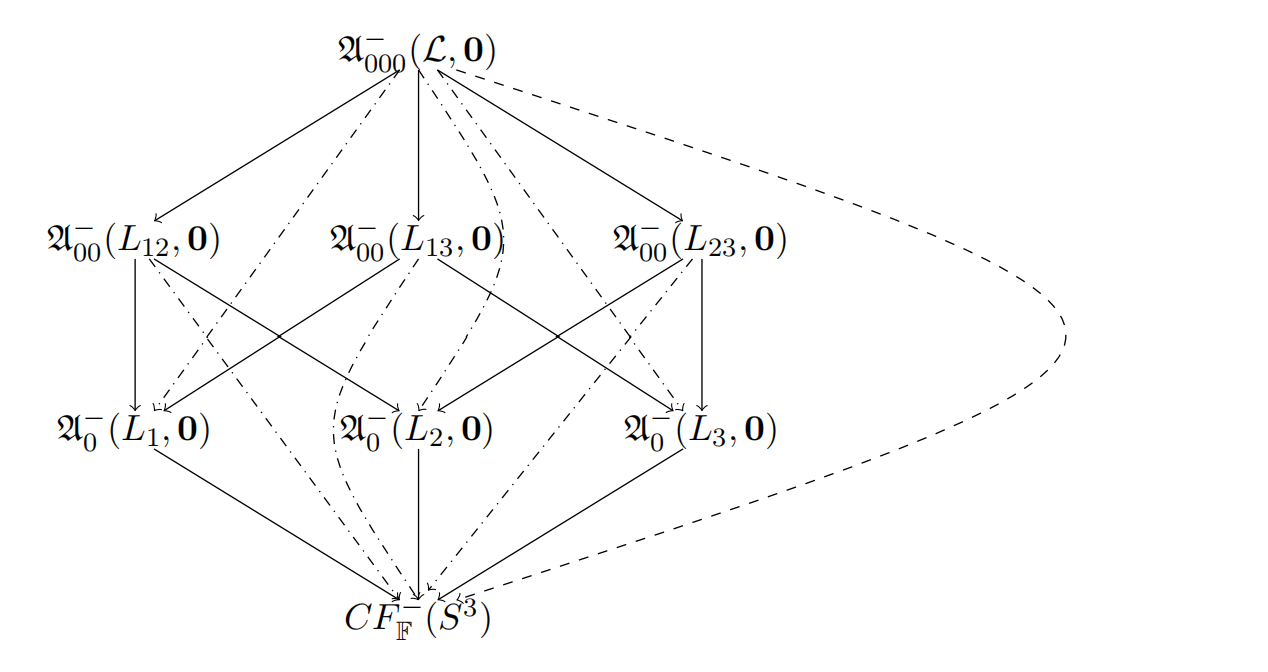}
  \caption{The surgery cube for $\mathbf{0}$-surgery on a homologically split three-component link: the vertex $I$ carries $\mathfrak{A}^-(L_I,\mathbf{s}_I)$, and the edges are the maps between sublink complexes.}
  \label{fig-cube}
\end{figure}

To see how homologically split simplify our argument, we will consider an example. For $n=3$ the cube has eight vertices, indexed by the sublinks of a three-component link. This is the diagram of \cite{GLLM23}. We reproduce the diagram in Figure~\ref{fig-cube}. The differentials of the spectral sequence are the maps between these vertex complexes.

\subsection{Triple linking number and the surgery spectral sequence}
\label{subsec:triple}

We now analyze the spectral sequence of Proposition~\ref{prop:surgeryss} for $S^3_{\mathbf{0}}(\Wh^i(L))$ and extract a uniform bound on the top grading of its reduced part. The key point is a computation of the higher differentials on tower part due to Lidman \cite{Lid10}. 

\begin{figure}[ht]
  \centering
  \includegraphics[width=0.75\textwidth]{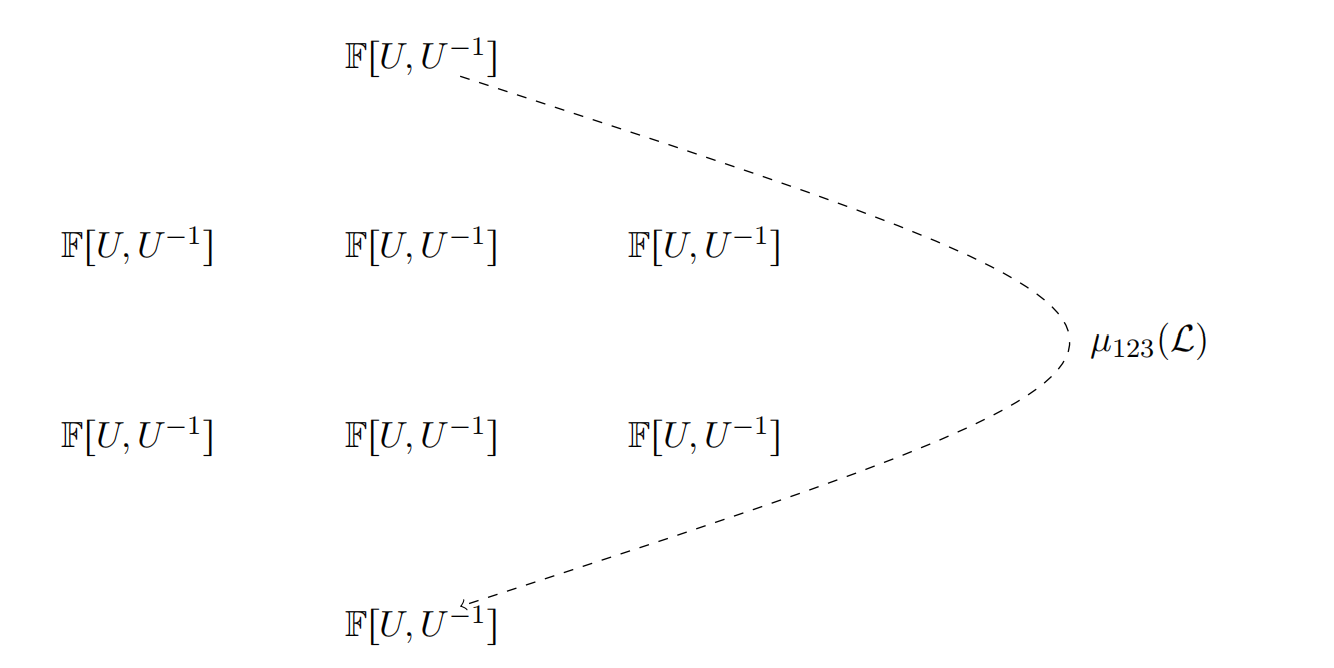}
  \caption{The surgery cube of $\HF^\infty$ for $\mathbf{0}$-surgery on a homologically split 3-component link. When $\mu_{123}=0$ the maps between the free towers vanish.}
  \label{fig-tlcube}
\end{figure}

The computation of \cite{Lid10} concerns the surgery spectral sequence converging to $\HF^\infty(Y)$. By \cite[Theorem~1.3]{Lid10}, the differentials $d_1$ and $d_2$ vanish. The interesting part is, the $E_3$ page is isomorphic to $\Lambda^*(H^1(Y;\F))\otimes\F[[U,U^{-1}]]$ and the differential $d_3$ is contraction with the canonical element
\[
  \mu_Y\in\Lambda^3 H_1(Y;\Z)/\mathrm{torsion},\qquad
  \langle\mu_Y,\,a\wedge b\wedge c\rangle=\langle a\cup b\cup c,\,[Y]\rangle,\quad a,b,c\in H^1(Y;\Z),
\]
and $d_r=0$ for all $r\ge4$. Thus the spectral sequence of infinity version collapses as soon as $\mu_Y=0$. When $n=3$, the surgery complex of $\HF^\infty$ is shown in Figure~\ref{fig-tlcube}.

In fact, when $\mu_Y=0$, all the maps between the free towers of the \emph{minus} spectral sequence vanish, because of the exact triangle for different versions, see \cite[Section 5]{GLLM23}. 

For $Y=S^3_{\mathbf{0}}(L)$ with $L$ homologically split, $\mu_Y$ is the triple linking number of $L$. Now we write $e_1,\dots,e_n$ for the basis of $H_1(Y;\Z)$ dual to the meridian of the components, one has
\begin{equation}\label{eq:muY}
  \mu_Y=\sum_{i<j<k}\bar\mu_{ijk}(L)\;e_i\wedge e_j\wedge e_k,
\end{equation}
where $\bar\mu_{ijk}(L)$ are the Milnor triple linking numbers \cite{GLLM23,MY07,Lid10}. Hence $\mu_Y=0$ if and only if all triple linking numbers of $L$ vanish. For crawling Casson handle, we have the following lemma.

\begin{lemma}\label{lem:triple}
For $L=\bigsqcup_{j=1}^n K_j$ as in Lemma~\ref{lem:boundarylink}, all triple linking numbers $\bar\mu_{ijk}(L)$ vanish by Lemma~\ref{lem:milnor}. Let $Y_m=S^3_{\mathbf{0}}(Wh^{+,m-N}(L))$ for $m\ge N$, then $\mu_{Y_m}=0$ for every $m$. Every differential of the minus surgery complex that maps a free $U$-tower to a free $U$-tower vanishes.
\end{lemma}
\begin{proof}
The Whitehead iterates $\Wh^{+,m-N}(L)$ and all the sublink are boundary links with vanishing triple linking numbers, so \eqref{eq:muY} gives $\mu_{Y_m}=0$. In the localized spectral sequence $d_3=0$, while $d_1=d_2=0$ and $d_r=0$ for $r\ge4$ \cite[Theorem 1.3]{Lid10}. Hence all differentials between free towers vanish. Therefore the corresponding tower-to-tower maps of the minus spectral sequence are zero.
\end{proof}

However, the complex at each vertex has $U$-torsion part. Thus the differentials are not completely controlled by this argument and need not vanish. We claim that the $U$-torsion part in $\HF^-(S^3_\mathbf{0}(L),\mathbf{s})$ can be controlled by the $U$-torsion $\mathfrak{A}^-_{\mathrm{tor}}(L_I,\mathbf{s}_I)$, where $\mathbf{s}$ is the unique torsion $Spin^c$ structure in $S^3_\mathbf{0}(L)$.

\begin{lemma}\label{lem:utorsion}
Consider the minus surgery spectral sequence of Proposition~\ref{prop:surgeryss}, converging to $\HF^-(S^3_\mathbf{0}(L),\mathbf{s})$. Suppose that every differential mapping a free tower to a free tower vanishes as in Lemma~\ref{lem:triple}. We define
\[
  E_1=\mathcal{T}^-\oplus\mathrm{Tors},\qquad
  \mathcal{T}^-=\bigoplus_I\F[U],\quad
  \mathrm{Tors}=\bigoplus_I\mathfrak{A}^-_{\mathrm{tor}}(L_I,\mathbf{s}_I).
\]
Then
\[
  \max\mathrm{gr}\big(\HF_{\mathrm{red}}(S^3_\mathbf{0}(L),\mathbf{s})\big)
  \ \le\ \max_{I}\ \max\mathrm{gr}\big(\mathfrak{A}^-_{\mathrm{tor}}(L_I,\mathbf{s}_I)\big).
\]
\end{lemma}
\begin{proof}
Firstly, the tower to tower part of $d_r$ vanishes by hypothesis. Then the torsion to tower part of $d_r$ vanishes because $\F[U]$ is torsion free. Hence the remains part of $d_r$ is the tower to torsion part and the torsion to torsion part. Therefore, $\mathrm{im}\ d_r$ lies in the $U$-torsion part at every page.

Now we define the $U$-free part of $E_r$ as $\mathcal{T}^-_r$ and the $U$-torsion part of $E_r$ as $\mathrm{Tors}_r$, with $\mathcal{T}^-_1=\mathcal{T}^-$ and $\mathrm{Tors}_1=\mathrm{Tors}$. We claim that at each page $\mathcal{T}^-_r$ is a free submodule of $\mathcal{T}^-$, and $\mathrm{Tors}_r$ is a subquotient of $\mathrm{Tors}$.

Since $\mathrm{im}\,d_r$ lies in the $U$-torsion part,
\[
  \mathrm{Tors}_{r+1}
  =\big(\ker d_r\cap\mathrm{Tors}_r\big)\big/\big(\mathrm{im}\,d_r\cap\mathrm{Tors}_r\big),
\]
So $\mathrm{Tors}_{r+1}$ is a subquotient of $\mathrm{Tors}_r$.

The contribution of $d_r$ to free part of $E_{r+1}$ is $\ker(d_r\colon\mathcal{T}^-_r\to\mathrm{Tors}_r)$. It is a submodule of the free $\F[U]$-module $\mathcal{T}^-_r$. This module is free, because $\F[U]$ is a principal ideal domain and $\mathcal{T}^-_1=\mathcal{T}^-$ is free as well. By induction the torsion of $E_\infty$ is a subquotient of $\mathrm{Tors}$, so no free class becomes $U$-torsion.

Finally, $\HF^-(S^3_\mathbf{0}(L),\mathbf{s})$ carries the filtration of the spectral sequence with associated graded $E_\infty$. Therefore, we have
\[
  \max\mathrm{gr}\,\HF_{\mathrm{red}}(S^3_\mathbf{0}(L),\mathbf{s})
  \le\max\mathrm{gr}\,\mathrm{Tors}
  =\max_{I}\max\mathrm{gr}\,\mathfrak{A}^-_{\mathrm{tor}}(L_I,\mathbf{s}_I).
\]
\end{proof}

\begin{remark}
    For the absolutely grading, each vertex has a grading shift by \[
  \mathrm{gr}^{\mathrm{abs}}
  =\mathrm{gr}+\frac{c_1(\mathfrak{z}_{\mathbf{s}}^J)^2-2\chi(W_\Lambda(J))-3\sigma(W_\Lambda(J))}{4}+|J|-|\varepsilon|.
\] Since the linking matrix $\Lambda=\mathbf{0}$ for each stage, the absolute grading of each vertex depends on relative grading with a grading shift independent of the stage.
\end{remark}

\section{Bordered link formula and satellite}\label{sec:borderedsec}

In this section, we would like to introduce Zemke's bordered link surgery formula and satellite formula in \cite{Zem17,Zem21,Zem21b,Zem23,CZZ24}.

In Zemke's language, a satellite operation with 2-component L-space links can be regarded as a pattern $DA$-module. Note that the positive Whitehead double corresponds to a 2-component L-space links surgery, while the negative Whitehead double operation does not.

\subsection{Link Floer complex notation}
\label{subsec:os-zemke}

We briefly recall the dictionary between the Ozsv\'ath--Szab\'o notations of Section~\ref{sec:linkfloer} and Zemke's notations. We refer readers to \cite{Zem17,Zem21,Zem23,CZZ24} for more details.

We begin with the link Floer complex. For a link $L\subseteq S^3$, we can rewrite the link Floer complex in \cite{OS08b} as $\mathcal{CFL}(L)$. $\mathcal{CFL}(L)$ is free over $R_n=\F[W_1,Z_1,\dots,W_n,Z_n]$ with a Maslov bigrading $(gr_{\mathbf{w}}, gr_{\mathbf{z}})$ and an $n$-component Alexander grading valued in $\mathbb{H}(L)=\prod_{i=1}^{n}\big(\Z+\tfrac{1}{2}\ell k(L_i,L\setminus L_i)\big)$. The differential of complex has bidegree $(-1,-1)$ and Alexander $A(\partial)=0$. Moreover, $\mathrm{gr}_w$ agrees with the Ozsv\'ath--Szab\'o homological grading \cite[Section8]{Zem17}.

To see the notations represent the same thing, we can recover the notation of Section~\ref{sec:linkfloer} by setting $U_i=W_iZ_i$. For $\mathbf{s}\in\mathbb{H}(L)$, the subcomplex $\mathcal{CFL}(L,\mathbf{s})$ is free over $\F[U_1,\dots,U_n]$ with $U_i\simeq U_j$ as endomorphisms, so its homology is an $\F[U]$-module as well.

\begin{remark}
    Many authors have different notations. By \cite[Remark~4.8]{CZZ24}, it admits generating sets $\mathcal{U},\mathcal{V}$ and $W,Z,U,T$ with $W=\mathcal{U}$, $Z=\mathcal{V}$ on the link Floer complex and $U=\mathcal{U}\mathcal{V}=WZ$, $T=\mathcal{V}=Z$ .
\end{remark}

\subsection{Bordered link surgery formula}\label{subsec:bordered}

We now introduce the bordered link surgery formula.

First, we introduce the algebra relevant to link Floer surgery. The \emph{surgery algebra} $\mathcal{K}$ is an algebra over the idempotent ring $\mathbf{I}=\mathbf{I}_0\oplus\mathbf{I}_1$, where $\mathbf{I}_\epsilon \cong \mathbb{F}$. We set
\[
  \mathbf{I}_0\mathcal{K}\mathbf{I}_0=\F[W,Z],\quad
  \mathbf{I}_1\mathcal{K}\mathbf{I}_0=\F[U,T,T^{-1}]\otimes\F\langle\sigma,\tau\rangle,\quad
  \mathbf{I}_1\mathcal{K}\mathbf{I}_1=\F[U,T,T^{-1}],\quad
  \mathbf{I}_0\mathcal{K}\mathbf{I}_1=0.
\]
Additionally, we have the relations \[\sigma W=UT^{-1}\sigma, \sigma Z=T\sigma, \tau W=T^{-1}\tau, \tau Z=UT\tau.\]
These relations in terms of two maps \[\phi^\sigma, \phi^\tau: \mathbb{F}[W,Z]\rightarrow \mathbb{F}[U,T,T^{-1}],\]
which are given by the formulas 
\[\phi^\sigma(W^iZ^j)=U^iT^{j-i} \text{ and } \phi^\tau(W^iZ^j)=U^jT^{j-i},\] encoding the maps in knot Floer surgery formula \cite{OS08a}.

\begin{remark}
    There are some ways to topologize the algebra $\mathcal{K}$, we refer readers to \cite{Zem21,Zem23} for more details. We follow the arguments in \cite{CZZ24}.
\end{remark}

We now consider some basic modules defined in Lipshitz--Ozsv\'ath--Thurston \cite{LOT15}. A \emph{type-D module} $X^{\mathcal{A}}$ over an algebra $\mathcal{A}$ is a right module $X$ with a map \[\delta^1\colon X\to X\otimes_{\mathbf{I}}\mathcal{A}\] satisfying \[(\mathbb{I}_X\otimes\mu_2)\circ(\delta^1\otimes\mathbb{I}_{\mathcal{A}})\circ\delta^1=0.\] A \emph{type-A module} ${}_{\mathcal{A}}X$ is a left module with operations $m_{n+1}\colon\mathcal{A}^{\otimes n}\otimes_{\mathbf{I}}X\to X$ satisfying the $A_\infty$ relations.

The \emph{box tensor product} $\boxtimes$ pairs a type-D module $X^{\mathcal{A}}$ with a type-A module ${}_{\mathcal{A}}M$. Its underlying space is $X\otimes_{\mathbf{I}}M$. Iterating the type-D structure map gives $\delta^1_k\colon X\to X\otimes\mathcal{A}^{\otimes k}$, and the differential contracts these algebra outputs against the type-A operations:
\[
  \partial^{\boxtimes}(x\otimes m)=\sum_{k\ge0}\big(\mathrm{id}_X\otimes m_{k+1}\big)\big(\delta^1_k(x)\otimes m\big).
\]
The type-D relation and the $A_\infty$ relations for the $m_{k+1}$ together imply $(\partial^{\boxtimes})^2=0$. Thus, box tensor product produce a chain complex \cite{LOT15}.

As an example, a null-homologous knot $K\subset Y$ with framing $\lambda$ gives a type-D module $\mathcal{X}_\lambda(Y,K)^{\mathcal{K}}$. Its $\mathbf{I}_0$-part corresponds to $\mathcal{CFK}(Y,K)$ and $\mathbf{I}_1$-part corresponds to $\CF^-(Y)$.

We construct the structure map $\delta^1$ as follows. The terms of the differential which are weighted by elements of $\mathbf{I}_0\mathcal{K}\mathbf{I}_0$ correspond to the differential of $\mathcal{CFK}(Y,K)$. The terms of the differential which are weighted by elements of $\mathbf{I}_1\mathcal{K}\mathbf{I}_1$ correspond to the differential of $CF^-(Y)$. Finally, we define the two differentials together with the $\sigma,\tau$ terms in \cite{Zem21,Zem23}. 

The Manolescu--Ozsv\'ath link surgery complex $\mathcal{C}_\Lambda(L)$ can be recovered by type-$D$ module $\mathcal{X}_\Lambda(S^3,L)^{\mathcal{K}^{\otimes|L|}}$ \cite{Zem21,Zem23}.  The module $\mathcal{X}_\Lambda(Y,L)$ is invariant of $(Y,L,\Lambda)$ up to homotopy \cite[Theorem~1.3]{Zem23}. In particular, \cite{Zem23} shows that\[\mathcal{X}_\Lambda(Y,L)^{\mathcal{K}^{\otimes n}}\cdot\mathbf{I}_0\simeq\mathcal{CFL}(Y,L)^{R_n}.\]

One of the useful properties is the \emph{connected sums formula} by \cite[Section 8]{Zem21}. Note that the $0$-framed solid torus gives a type-A module ${}_{\mathcal{K}}\mathcal{D}$ with $\mathbf{I}_0\mathcal{D}=\F[W,Z]$, $\mathbf{I}_1\mathcal{D}=\F[U,T,T^{-1}]$ and $m_2(\sigma,x)=\phi^\sigma(x)$, $m_2(\tau,x)=\phi^\tau(x)$. We can define the "transfer" bimodule as ${}_{\mathcal{K}|\mathcal{K}}\mathbb{I}^{\Supset}$, with $(\mathbf{I}_0|\mathbf{I}_0)\cdot\mathbb{I}^{\Supset}=\F[W,Z]$, $(\mathbf{I}_1|\mathbf{I}_1)\cdot\mathbb{I}^{\Supset}=\F[U,T,T^{-1}]$ . Its $m_2$ is polynomial multiplication with  $m_2(a|a',x)=aa'\cdot x$. The operation $m_3$ applies $\phi^\sigma,\phi^\tau$ as,
\[
  m_3(\sigma|1,1|\sigma,x)=\phi^\sigma(x),\quad m_3(\tau|1,1|\tau,x)=\phi^\tau(x),\quad
  m_3(1|\sigma,\sigma|1,x)=m_3(1|\tau,\tau|1,x)=0.
\] 
One has
\[
  \mathcal{X}_{\Lambda_1+\Lambda_2}(L_1\#L_2)^{\otimes^{n_1+n_2-1}\mathcal{K}}\boxtimes{}_{\mathcal{K}}\mathcal{D}
  \simeq\big(\mathcal{X}_{\Lambda_1}(L_1)^{\otimes^{n_1}\mathcal{K}}\otimes\mathcal{X}_{\Lambda_2}(L_2)^{\otimes^{n_2}\mathcal{K}}\big)\boxtimes{}_{\mathcal{K}|\mathcal{K}}\mathbb{I}^{\Supset}.
\]

\begin{remark}
Throughout the remainder of the paper, we use finite free, absolutely graded type-\(D\) models \(\mathcal Z(L)\) in Zemke's graded homotopy type of the link Floer complex $\mathcal{CFL}(L)$. The generalized complexes \(\mathfrak A^-(L,\mathbf s)\) are computed from the same model. Let \(\max\mathrm{gr}(\mathcal{Z})\) denotes the maximum \(\mathrm{gr}_{\mathbf w}\) grading of the basis generators of such a model \(\mathcal{Z}\), then
\[
  \max\mathrm{gr}\,H_*(\mathfrak A^-(L,\mathbf s))\leq \max\mathrm{gr}(\mathcal{Z}).
\]
Indeed, every homogeneous cycle \(y=\sum_x p_x x\) satisfies
\(\mathrm{gr}_{\mathbf w}(p_x)\leq0\), since \(\mathrm{gr}_{\mathbf w}(W_i)=-2\) and \(\mathrm{gr}_{\mathbf w}(Z_i)=0\). Therefore, we have \(\mathrm{gr}_{\mathbf w}(y)\leq
\mathrm{gr}_{\mathbf w}(x)\leq \max\mathrm{gr}(\mathcal{Z})\) for every homogeneous cycle. Therefore, we can choose the suitable model inductively and will not make distinctions.

Accordingly, \(\max\mathrm{gr}(\mathcal{CFL}(L))\) (or the link Floer complex of its sublinks) below always means \(\max\mathrm{gr}(\mathcal{Z})\) for the model we choose as well. 
\end{remark}

\subsection{The satellite complex $\mathbb{X}(P,L,0)$}
\label{subsec:XPLO}

\begin{figure}[ht]
  \centering
  \includegraphics[width=0.6\textwidth]{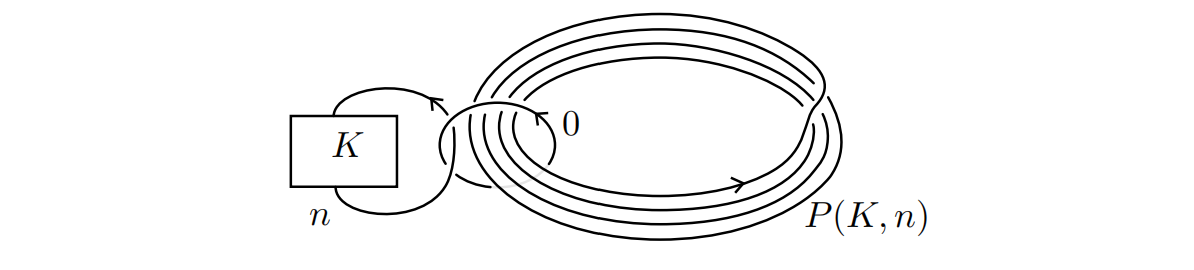}
  \caption{The satellite $P(K,n)$ as $n$-surgery on $K$ and $0$-surgery on $\mu$ in $K\#H\#L_P$.}
  \label{fig-satellite}
\end{figure}

Let $P\subset S^1\times D^2$ be a pattern and $K\subset Y$ a knot with Morse framing $\lambda$. Geometrically the satellite $P(K,\lambda)$ is obtained by deleting a tubular neighbourhood of $K$ and gluing in the pattern complement $(S^1\times D^2,P)$, matching the longitude of $K$ with the longitude $\lambda$ \cite[Section 2]{CZZ24}. We can describe $(S^1\times D^2,P)$ as a knot in the complement of a meridian $\mu\subset S^3$. Then we let
\[
  L_P=\mu\cup P
\]
be the associated two-component link, and $H$ denote the negative Hopf link. Then $P(K,n)$ is the result of $n$-surgery on $K$ and $0$-surgery on $\mu$ in the three-component link
\[
  K\#H\#L_P,
\]
see Figure~\ref{fig-satellite}. For a link companion $L=\bigsqcup_{j=1}^n K_j$, we perform this construction componentwise.

Now we consider the bordered link surgery formula. Applying the connected sums formula, each of the three link components contributes a bordered module.\cite[Section 9]{CZZ24} gives
\begin{equation}\label{eq:sat91}
  \mathcal{CFK}(P(K,n))^{\F[W,Z]}\simeq
  \mathcal{X}_n(K)^{\mathcal{K}}\boxtimes{}_{\mathcal{K}}\mathcal{H}_-^{\mathcal{K}}\boxtimes{}_{\mathcal{K}}\mathcal{X}_{(0,0)}(L_P)^{\F[W,Z]},
\end{equation}
where ${}_{\mathcal{K}}\mathcal{H}_-^{\mathcal{K}}$ is the $(0,0)$-framed bimodule of the negative Hopf link. The last two factors depend only on the pattern, so we define the \emph{pattern module}
\[
  {}_{\mathcal{K}}\mathcal{P}(L_P)^{\F[W,Z]}:={}_{\mathcal{K}}\mathcal{H}_-^{\mathcal{K}}\boxtimes{}_{\mathcal{K}}\mathcal{X}_{(0,0)}(L_P)^{\F[W,Z]}.
\]
Equation~\eqref{eq:sat91} shows that satellite is box tensoring the companion module with this fixed pattern module. For our link companion, the leftmost factor is the $0$-framed link module $\mathcal{X}_{\mathbf{0}}(L)^{\mathcal{K}^{\otimes n}}$ of Section~\ref{subsec:bordered}, and the pattern module is applied componentwise
\[
  \mathbb X(P,L,0)^{R_n}
  \simeq
  \mathcal X_{\mathbf 0}(L)^{R_{n-1}\otimes\mathcal K_j}
  \boxtimes_{\mathcal K}
  {}_{\mathcal K}\mathcal P(L_P)^{\F[W,Z]} .
\]

The box tensoring of pattern module is computable when $L_P$ is a two-component L-space link. In \cite[Section 5]{CZZ24}, the authors build
\[
  \mathcal{Y}^0(L)^R=\bigoplus_{s\in\Z+\frac{\ell k(L_1,L_2)}{2}}\mathcal{C}_s^R,
\]
where $\mathcal{C}_s$ is a staircase determined by the \emph{$h$-function} $H_L(s,-)$ \cite{GN15,GN16,Liu19}. For each $t$, the staircase has a generator $\mathbf{x}_{(s,t)}$ satisfying
\[
  H_L(s,t+1)=H_L(s,t),\qquad H_L(s,t-1)=H_L(s,t)+1,
\]
with grading
\[
  \mathrm{gr}_{\mathbf{w}}(\mathbf{x}_{(s,t)})=-2H_L(s,t),\qquad
  \mathbf{A}(\mathbf{x}_{(s,t)})=(s,t),\qquad
  \mathrm{gr}_{\mathbf{z}}=\mathrm{gr}_{\mathbf{w}}-2(s+t).
\]
Then the $\mathbf{y}$-generators join consecutive $\mathbf{x}$'s.

Now we consider the structure relations. The type-$A$ operations are chosen to be $\F[U]$-linear. All operations involving powers of $U$ are then determined by $U$-linearity from the basic maps $L_W,L_Z,h_{W,Z},h_{Z,W}$. We have chain maps
\[
  L_W:\mathcal{C}_s\to\mathcal{C}_{s-1},\qquad L_Z:\mathcal{C}_s\to\mathcal{C}_{s+1}
\]
of bidegrees $(-2,0)$ and $(0,-2)$, and maps $h_{W,Z},h_{Z,W}:\mathcal{C}_s\to\mathcal{C}_s$ of bidegree $(-1,-1)$ with
\[
  \partial(h_{W,Z})=L_W\circ L_Z+\mathrm{id}\otimes U,\qquad
  \partial(h_{Z,W})=L_Z\circ L_W+\mathrm{id}\otimes U.
\]
One then sets $\delta^1_2(Z^n,-)=L_Z^{\circ n}$, $\delta^1_2(W^n,-)=L_W^{\circ n}$, and
\[
  \delta^1_3(W^i,Z^j,-)=\sum_{k=1}^{\min(i,j)}U^{k-1}\,L_W^{\,i-k}\circ h_{W,Z}\circ L_Z^{\,j-k},
\]
with the $Z^i,W^j$ analogue using $h_{Z,W}$, and $\delta^1_n=0$ for $n>3$. The $\sigma,\tau$ actions are defined similarly via $h_{\sigma,W},h_{\sigma,Z},h_{\tau,W},h_{\tau,Z}$ \cite[Section 5.5]{CZZ24}. The structure relations hold and the module is unique up to homotopy. Then we have
\begin{equation}\label{eq:formal}
  {}_{\mathcal{K}}\mathcal{Y}_\Lambda(L)^R\simeq{}_{\mathcal{K}}\mathcal{X}_\Lambda(L)^R.
\end{equation}

We now consider the positive Whitehead pattern. Let $L_P=Wh^+$ be the positively clasped Whitehead link. Its Alexander polynomial is
\[
  \Delta_{Wh^+}(t_1,t_2)=-(t_1-1)(t_2-1),
\]
the $H$-function is computed:
\[
  H_{Wh^+}(s_1,s_2)=\max\big(0,\,-s_1,\,-s_2,\,-s_1-s_2\big)+\delta_{(s_1,s_2),(0,0)} .
\]
The table stabilises in both directions as follows.
\[
\begin{array}{c|ccccccc}
 s_2\backslash s_1 & \cdots & -2 & -1 & 0 & 1 & 2 & \cdots\\ \hline
 \vdots & \ddots & \vdots & \vdots & \vdots & \vdots & \vdots & \\
 1  & \cdots & 2 & 1 & 0 & 0 & 0 & \cdots\\
 0  & \cdots & 2 & 1 & 1 & 0 & 0 & \cdots\\
 -1 & \cdots & 3 & 2 & 1 & 1 & 1 & \cdots\\
 \vdots & & \vdots & \vdots & \vdots & \vdots & \vdots & \ddots
\end{array}
\]
Since $\ell k(\mu,P)=0$, the index $s$ runs over $\Z$. Then we have for every $s\neq0$, a single-generator staircase
\[
  \mathcal{C}_s=\F[W,Z]\cdot\mathbf{x}_{(s,0)},\qquad
  \mathrm{gr}(\mathbf{x}_{(s,0)})=(-2\max(0,-s),\ -2\max(0,s)),\qquad
  \mathbf{A}(\mathbf{x}_{(s,0)})=(s,0),
\]
while $s=0$, $\mathcal{C}_0$ has
$\mathbf{x}_0,\mathbf{y}_0,\mathbf{z}_0$ of gradings $(0,-2),(-1,-1),(-2,0)$.

\begin{figure}[ht]
  \centering
  \includegraphics[width=0.9\linewidth]{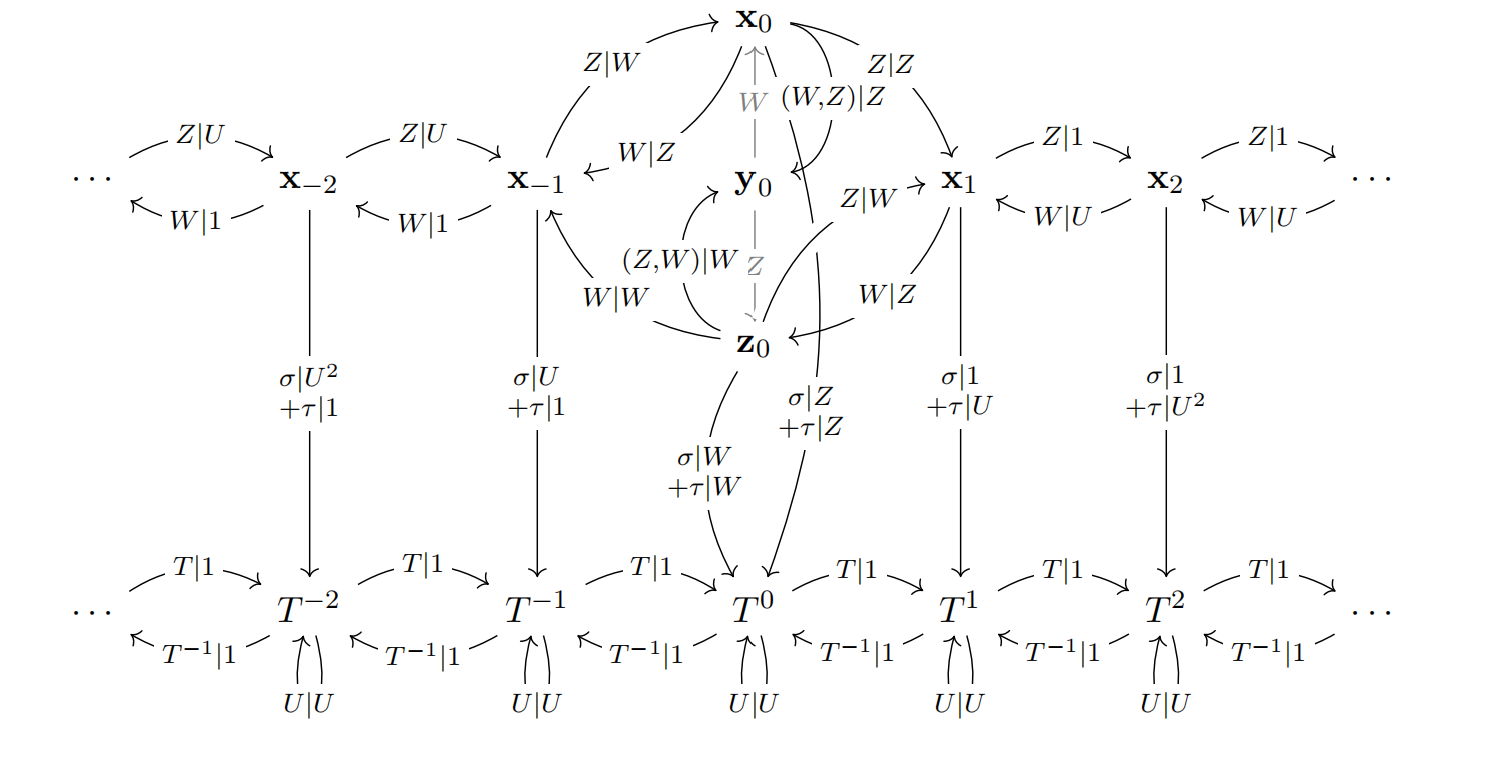}
  \caption{The simplified $DA$-bimodule of the positively clasped Whitehead link $Wh^+$}
  \label{fig-whitehead}
\end{figure}

The bimodule ${}_{\mathcal{K}}\mathcal{X}(Wh^+)^{\F[W,Z]}$ is displayed in Figure~\ref{fig-whitehead}, see \cite[Section 6.2]{CZZ24}.

\subsection{The two-component link surgery hypercube}
\label{subsec:efmj}

Now we consider the satellite for one component $K_j$ of the link $L$. We will write the complex $\mathbb{X}(P,L,n)^{R_n}$ in Section~\ref{subsec:XPLO} as a 2-dimensional hypercube:

\[
  \mathbb{X}(P,L,n)^{R_n}
  \;=\;
  \begin{tikzcd}[column sep=large, row sep=large]
    \mathbb{E}
      \arrow[r, "\Phi^{\mu}+\Phi^{-\mu}"]
      \arrow[d, "\Phi^{K_j}+\Phi^{-K_j}"']
      \arrow[dr, gray, "\textcolor{gray}{\Phi^{\pm K_j,\pm\mu}}"{description}]
    & \mathbb{F} \arrow[d, "\Phi^{K_j}+\Phi^{-K_j}"] \\
    \mathbb{J} \arrow[r, "\Phi^{\mu}+\Phi^{-\mu}"']
    & \mathbb{M}
  \end{tikzcd}
\]

In the link surgery hypercube, we can write the vertex as $\mathbb{E},\mathbb{F},\mathbb{J},\mathbb{M}$ \cite[Section 9]{CZZ24}. $\mathbb{E}$ is the link Floer complex of the link $(L- K_j)\bigsqcup (K_j\#H\#L_P)$ at the given $\mathrm{Spin}^c$ structure. $\mathbb{F}$ corresponds to the complex surgered along the $\mu$-direction, $\mathbb{J}$ corresponds to the complex surgered along the $K_j$-direction, and $\mathbb{M}$ resolves both.

The four complexes $\mathbb{E},\mathbb{F},\mathbb{J},\mathbb{M}$ are built from pattern and companion. 

We describe the positive Whitehead double pattern first. We consider the surgery bimodule ${}_{\mathcal{K}}\mathcal{X}_{(0,0)}(L_P)^{\F[W,Z]}$ in Figure~\ref{fig-whitehead}.
Idempotent $0$ has pattern staircases $\mathcal{C}_{t_0}$, joined horizontally by $Z|L_Z$, $W|L_W$ and $(W,Z)|h_{W,Z}$, $(Z,W)|h_{Z,W}$.
Idempotent $1$ has $T^{t_0}\mathcal{S}$, joined by $T|1$, $T^{-1}|1$ and $U|U$. The vertical arrows $\sigma|L_\sigma$, $\tau|L_\tau$ connect the rows.

We build the pattern $DA$-modules as in \cite[Section 9]{CZZ24},
\[
  \mathcal{E}_{s,t}=
  \begin{cases}
    \mathcal{C}_{t-\frac12}[\,2s+1,\,0\,], & s<0,\\[2pt]
    \mathcal{C}_{t+\frac12}[\,0,\,-2s+1\,], & s>0,
  \end{cases}
  \qquad
  \mathcal{F}_{s,t}=\mathcal{S}\big[\min(2s+1,0),\,\min(0,-2s-1)\big],
\]
\[
  \mathcal{J}_{s,t}=\mathcal{C}_{t+\frac12},\qquad \mathcal{M}_{s,t}=\mathcal{S},
\]
where $[a,b]$ shifts $(\mathrm{gr}_{\mathbf{w}},\mathrm{gr}_{\mathbf{z}})$ by $(a,b)$. 

Now we describe the companion part. Fix the component $K_j$ being satellited. Then the idempotent $0$ part is the link Floer complex $\mathcal{CFL}(L)$. Idempotent $1$ part is the $n-1$-component sublink module in \cite{Zem23},
\[
  B_j(L):=\mathcal{X}_{\mathbf0}(L)\cdot\mathbf{I}_1^{(j)}
  \simeq \mathcal{X}_{\mathbf0}\big(S^3,\,L\setminus K_j\big)\otimes\F[T_j,T_j^{-1}]
  \simeq \mathcal{CFL}(L\setminus K_j)\otimes\F[T_j,T_j^{-1}].
\]

The four complexes are the box products of a companion factor with a pattern factor:
\[
  E_{s,t}=\big(\mathcal{CFL}(L)\boxtimes\mathcal{E}_{*,t}\big)_{A_j=s},
  \qquad
  F_{s,t}=A^{(j)}_{s_j+\frac12}(L)^{\F[U_j]}\boxtimes{}_{\F[U]}\mathcal{S}^{\F[W,Z]},
\]
\[
  J_{s,t}=B_j(L)^{\F[U_j]}\boxtimes{}_{\F[U]}\mathcal{C}_{t+\frac12},
  \qquad
  M_{s,t}=B_j(L)^{\F[U_j]}\boxtimes{}_{\F[U]}\mathcal{S},
\]
where $A^{(j)}_{s_j+\frac12}(L)\subseteq\mathcal{CFL}(L)$ is the $\F[U]$-subcomplex in $j$-th Alexander grading $s_j+\frac12$. $E_{s,t}$ is the summand of the box product in $j$-th Alexander coordinate $s$. Then we can write the total complexes as
\[
  \mathbb{E}=\bigoplus_{s,t} E_{s,t},\qquad
  \mathbb{F}=\bigoplus_{s,t}\big(F_{s}\times\{t\}\big),\qquad
  \mathbb{J}=\bigoplus_{s,t}\big(J_{t}\times\{s\}\big),\qquad
  \mathbb{M}=\bigoplus_{s,t}\big(M\times\{s,t\}\big),
\]
over $\mathbb{H}(P)=\big(\Z+\tfrac12\big)\times\big(\Z+\tfrac{\ell k(\mu,P)-1}{2}\big)$. 

\begin{remark}
    Indeed, in the full link surgery hypercube, they sit at the cube point as
\[
  (0,0,0,\underbrace{0,\dots,0}_{n-1}),\quad
  (0,1,0,\underbrace{0,\dots,0}_{n-1}),\quad
  (1,0,0,\underbrace{0,\dots,0}_{n-1}),\quad
  (1,1,0,\underbrace{0,\dots,0}_{n-1}),
\]
where the first three coordinates correspond to the $(K_j,\mu,P)$ and $n-1$ zeros correspond to the remaining components of $L$.
\end{remark}

\begin{figure}[ht]
  \centering
  \includegraphics[width=\linewidth]{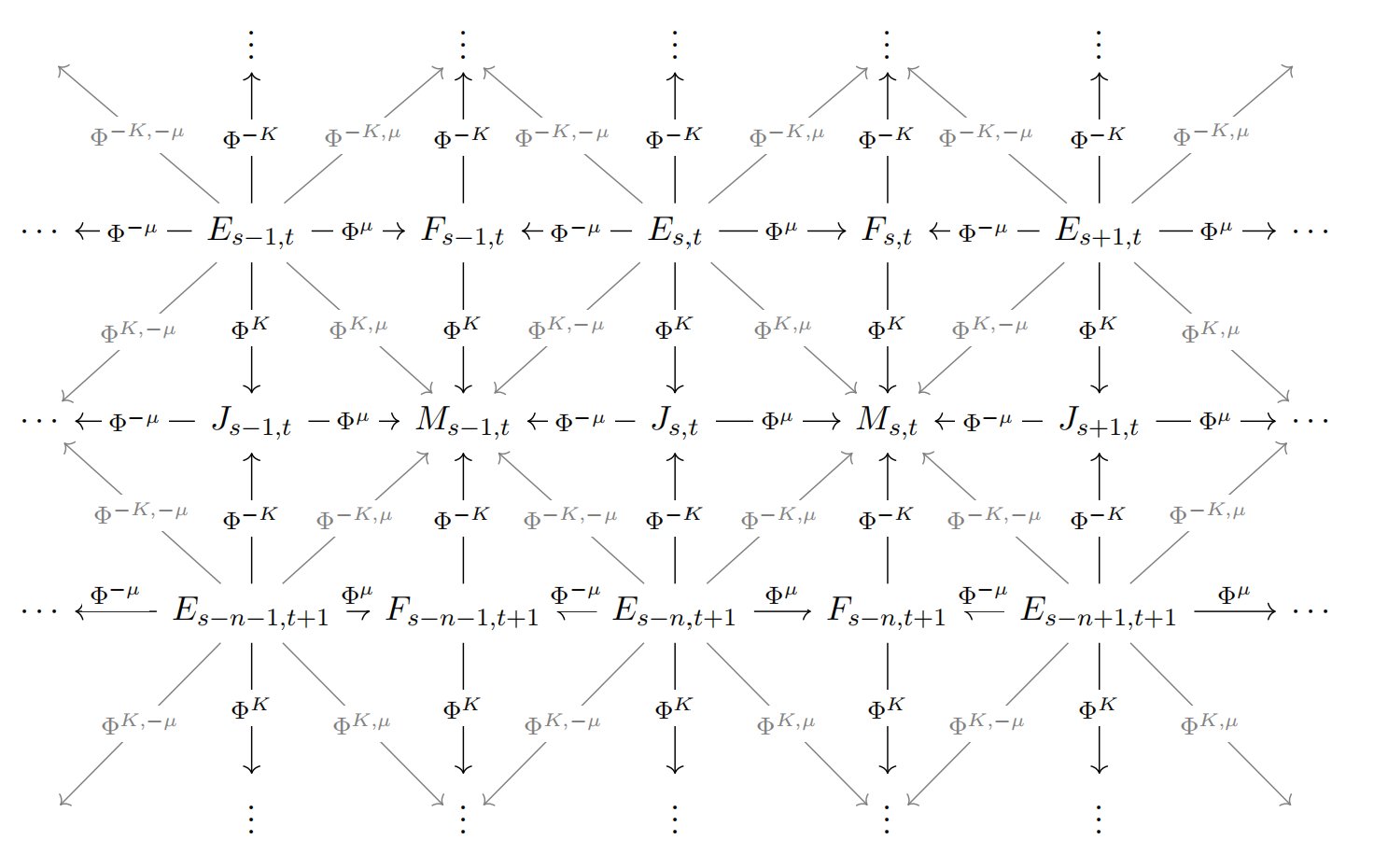}
  \caption{The $n$-surgery satellite hypercube $\mathbb{X}(P,L,n)$: the complexes $\mathbb{E},\mathbb{F},\mathbb{J},\mathbb{M}$ at the cube points, length-$1$ / length-$2$ maps.}
  \label{fig-EFMJ0}
\end{figure}

The hypercube is
\[
  \mathbb{E}\xrightarrow{\Phi^{\mu}+\Phi^{-\mu}}\mathbb{F},\quad
  \mathbb{E}\xrightarrow{\Phi^{K_j}+\Phi^{-K_j}}\mathbb{J},\quad
  \mathbb{F}\xrightarrow{\Phi^{K_j}+\Phi^{-K_j}}\mathbb{M},\quad
  \mathbb{J}\xrightarrow{\Phi^{\mu}+\Phi^{-\mu}}\mathbb{M},
\]
with diagonal $\mathbb{E}\to\mathbb{M}$ corresponds to the length-$2$ maps. Figure~\ref{fig-EFMJ0} displays the $0$-surgery hypercube when $n=0$.

Now we describe the maps and box tensor. The length-$1$ maps are obtained by box tensoring the companion with the bimodule morphisms $f^{\pm K_j},f^{\pm\mu}$ of \cite[Section 9.3]{CZZ24}. $\Phi^{K_j}\colon E_{s,t}\to J_{s,t}$ is obtained by boxing the companion with $f^{K_j}$, form as $\sigma|U^2L_Z,\ \sigma|UL_Z,\ (\sigma,W)|h_{\sigma,W},\dots$. $\Phi^{\mu}\colon E_{s,t}\to F_{s,t}$ is built from $L_\sigma$ together with the $(f^\mu)^1_2$ terms. Then $\Phi^{-K_j},\Phi^{-\mu}$ replace $\sigma\to\tau$ and $L_Z\to L_W$.

The square commutes up to the length-$2$ maps
\[
  \Phi^{K_j,\mu}=\sigma|h_{\sigma,Z},\quad
  \Phi^{K_j,-\mu}=\sigma|h_{\tau,Z},\quad
  \Phi^{-K_j,\mu}=\tau|h_{\sigma,W},\quad
  \Phi^{-K_j,-\mu}=\tau|h_{\tau,W}.
\]

\begin{remark}
    Every step of \cite[Section 9]{CZZ24} that involves only the pattern and the morphisms $f^{\pm K},f^{\pm\mu}$ carries over verbatim.
\end{remark}

\subsection{Gradings}
\label{subsec:gradings}

We consider the absolute gradings of the four complexes of Section~\ref{subsec:efmj}. Throughout, the Maslov grading is a bigrading $(\mathrm{gr}_{\mathbf{w}},\mathrm{gr}_{\mathbf{z}})$ in which $W$ has degree $(-2,0)$ and $Z$ has degree $(0,-2)$, and the differential has bidegree $(-1,-1)$. The Alexander grading is multi-valued in $\mathbb{H}(L)=\prod_i\big(\Z+\tfrac12\ell k(L_i,L\setminus L_i)\big)$.

There are two normalizations of the Alexander grading on the surgery complex \cite[Section 4.4]{CZZ24}: the $\sigma$-\emph{normalized} grading $A^\sigma(\mathbf{x})\in\mathbb{H}(L)$, preserved by the maps $\Phi^{+K_i}$, and the \emph{sublink-normalized} grading $A^\varepsilon(\mathbf{x})\in\mathbb{H}(L_\varepsilon)$, preserved by $\Phi^{-K_i}$. 
They are related by
\[A^\varepsilon(\mathbf{x})=\pi_{L,L_\varepsilon}\big(A^\sigma(\mathbf{x})\big),
  \qquad
  \pi_{L,L_\varepsilon}:\ s_i\longmapsto s_i-\frac{\ell k(K_i,\,L\setminus L_\varepsilon)}{2}
  \quad(\varepsilon_i=0),
\]
and the Maslov and Alexander gradings satisfy
\[
  \frac{\mathrm{gr}_{\mathbf{w}}-\mathrm{gr}_{\mathbf{z}}}{2}=\sum_{K_i\subseteq L_\varepsilon}A_i^\varepsilon .
\]
They fix the relative gradings on each complex once the Alexander grading is fixed.

The absolute gradings come from the surgery cobordism. Let $J$ be the union of the surgered
components, $W_\Lambda(J)$ the trace of surgery along $J$ (oriented as a cobordism from $S^3$ to
$S^3_\Lambda(J)$), and $\mathfrak{z}_{\mathbf{s}}^J$ the $\mathrm{Spin}^c$ structure determined by
$\mathbf{s}$. By \cite[Theorem~10.8]{Zem23}, the absolute Maslov grading is
\[
  \mathrm{gr}_{\mathbf{w}}^{\mathrm{abs}}
  =\mathrm{gr}_{\mathbf{w}}+\frac{c_1(\mathfrak{z}_{\mathbf{s}}^J)^2-2\chi(W_\Lambda(J))-3\sigma(W_\Lambda(J))}{4}+|J|-|\varepsilon|.
\]

Since we consider the satellite surgery on a homologically splitting link, we can consider the three-component
link $K\#H\#L_P$ with $J=K\cup\mu$. The trace has
\[
  \chi(W_\Lambda(J))=2,\qquad \sigma(W_\Lambda(J))=0,\qquad |J|=2.
\]
Then $H_2(W_\Lambda(J))\cong\Z^2$ is generated by the cores $\Sigma_K,\Sigma_\mu$ of the $2$-handles,
with intersection form
\[
  \langle\Sigma_K,\Sigma_K\rangle=n,\qquad
  \langle\Sigma_K,\Sigma_\mu\rangle=-1,\qquad
  \langle\Sigma_\mu,\Sigma_\mu\rangle=0 .
\]
Writing $l=\ell k(\mu,P)$ and $\Sigma=\Sigma_K+\Sigma_\mu+\Sigma_P$ with
$\Sigma_P=-l\,\Sigma_K-nl\,\Sigma_\mu$, the $\mathrm{Spin}^c$ structure $\mathfrak{z}_{\mathbf{s}}^J$
for $\mathbf{s}=(s,t,r)$ is characterized by
\[
  \frac{\langle c_1(\mathfrak{z}_{\mathbf{s}}^J),\Sigma_K\rangle-\Sigma\cdot\Sigma_K}{2}=-s,
  \qquad
  \frac{\langle c_1(\mathfrak{z}_{\mathbf{s}}^J),\Sigma_\mu\rangle-\Sigma\cdot\Sigma_\mu}{2}=-t,
\]
which gives
\[
  c_1(\mathfrak{z}_{\mathbf{s}}^J)=(1+2t-l)\,PD[\Sigma_K]+\big(1+2s+(2t-l)n\big)\,PD[\Sigma_\mu],
\]
\[
  c_1(\mathfrak{z}_{\mathbf{s}}^J)^2=\big(1-(2t-l)^2\big)n-2(1+2t-l)(1+2s).
\]
Therefore we have
\begin{equation}\label{eq:grw}
\begin{aligned}
  \mathrm{gr}_{\mathbf{w}}^{\mathrm{abs}}
  =\mathrm{gr}_{\mathbf{w}}+\frac{\big(1-(2t-l)^2\big)n-2(1+2t-l)(1+2s)+4}{4}-|\varepsilon|.
\end{aligned}
\end{equation}
Moreover, the output Alexander grading of the satellited component is
\begin{equation}\label{eq:Aabs}
  A_j^{\mathrm{out}}=r+\frac{\langle c_1(\mathfrak{z}_{\mathbf{s}}^J),\Sigma_P\rangle-\Sigma\cdot\Sigma_P}{2}=r+(s+tn)l ,
\end{equation}
where $r$ is the $P$-coordinate of the $j$-th pattern. The remaining Maslov component follows from the relative relation, summed over all components,
\[
  \mathrm{gr}_{\mathbf{z}}^{\mathrm{abs}}=\mathrm{gr}_{\mathbf{w}}^{\mathrm{abs}}-2\sum_{i=1}^{n}A_i^{\mathrm{out}} .
\]
The integer $|\varepsilon|$ is $0$ on $\mathbb{E}$, $1$ on $\mathbb{F},\mathbb{J}$ and $2$ on
$\mathbb{M}$.

For $0$-surgery on the Whitehead pattern, $n=0$ and $l=\ell k(\mu,P)=0$, so $\langle\Sigma_K,\Sigma_K\rangle=n=0$ and \eqref{eq:grw}, \eqref{eq:Aabs} reduce to
\[
  \mathrm{gr}_{\mathbf{w}}^{\mathrm{abs}}=\mathrm{gr}_{\mathbf{w}}+1-\tfrac12(1+2t)(1+2s)-|\varepsilon|,
  \qquad A_j^{\mathrm{out}}=r.
\]

\section{Truncation}\label{sec:truncsec}

In this section, we describe how to truncate the $\mathbb{E},\mathbb{F},\mathbb{J},\mathbb{M}$ surgery complex of Section~\ref{subsec:efmj}. We first recall the homological perturbation theory for $A_\infty$-module.

\subsection{Homological perturbation}
\label{subsec:hpt}

The truncations replace a large complex by a smaller one. Our tool is the homological perturbation theory. We recall some lemmas the truncation uses. We assume all the fields are characteristic $2$.

\begin{definition}\label{def:sdr}
A \emph{strong deformation retraction} of a chain complex $(C,d)$ onto $(Z,\delta)$ consists of
chain maps $i\colon Z\to C$ and $\pi\colon C\to Z$ with $\pi i=\mathrm{id}_Z$ and
$i\pi-\mathrm{id}_C=\partial h+h\partial$ for a homotopy $h\colon C\to C$. They satisfy $\pi h=0$, $hi=0$ and $h^2=0$. We denote it by
\[
\begin{tikzcd}[column sep=small]
(C,d) \arrow[r, shift left=0.8, "\pi"]
      \arrow[out=160, in=200, loop, distance=10mm, "h"']
& (Z,\delta) \arrow[l, shift left=0.8, "i"]
\end{tikzcd}
\]
\end{definition}

Now we recall the homological perturbation lemma as below.

\begin{figure}[ht]
\centering
\includegraphics[width=0.9\linewidth]{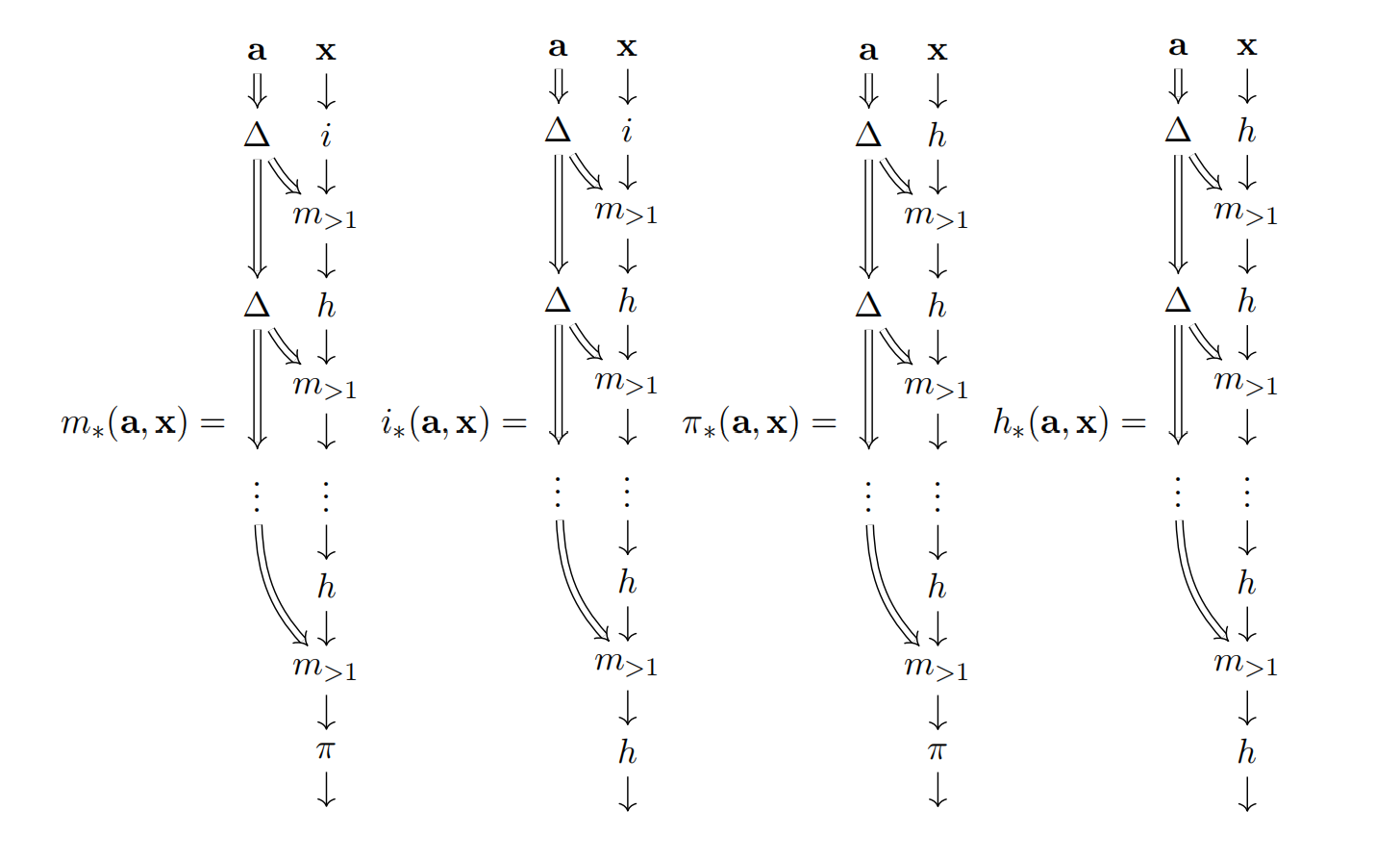}
\caption{The tree formulas for the transferred $A_\infty$-structure and the morphisms $i_*,\pi_*,h_*$}
\label{fig-hpttrees}
\end{figure}

\begin{lemma}[{\cite[Lemma~3.6]{CZZ24}}]\label{lem:hptAinfty}
Let $A$ be an associative algebra over $\mathbf k$ of characteristic $2$, let ${}_A M$ be an
$A_\infty$-module over $A$, and let $Z$ be a chain complex of $\mathbf k$-modules admitting a strong deformation retraction of chain complexes
\[
\begin{tikzcd}[column sep=small]
M \arrow[r, shift left=0.8, "\pi"]
  \arrow[out=160, in=200, loop, distance=8mm, "h"']
& Z. \arrow[l, shift left=0.8, "i"]
\end{tikzcd}
\] Then $Z$ carries an induced $A_\infty$-module structure ${}_A Z$, and $i,\pi,h$ extend to $A_\infty$-morphisms $i_*,\pi_*,h_*$ giving a strong deformation retraction of $A_\infty$-modules from ${}_A M$ to ${}_A Z$. The structure maps and $i_*,\pi_*,h_*$ are given by the tree formulas of Figure~\ref{fig-hpttrees}.
\end{lemma}

The $A_\infty$-algebra version, with the structure maps given by sums over planar trees, is due to Kontsevich--Soibelman \cite[Section~6.4]{KS01}. Background and historical context are in Keller \cite[Section~3.3]{Kel01} and Seidel \cite[Remark~1.15]{Sei08}. Here is a basic formalism, and we will have use for this perspective.

\begin{lemma}[{\cite[Lemma~3.7]{CZZ24}}]\label{lem:hpt}
Let $(C,d)$ be a chain complex and $\alpha$ an endomorphism with Maurer--Cartan relation \[\alpha^2+[d,\alpha]=0,\] i.e. $(C,d+\alpha)$ is a chain complex.
Suppose $(C,d)$ strongly deformation retracts onto $(Z,\delta)$ as in Definition~\ref{def:sdr}.
Assume that $1+h\alpha$ is invertible and $\pi h=0$, $hi=0$ and $h^2=0$. Then there is $\beta$ on $Z$ with $\beta^2+[\delta,\beta]=0$ and a strong deformation retraction
\[\begin{tikzcd}[column sep=small]
{(C,d+\alpha)} \arrow[r, shift left=0.8, "\Pi"]
  \arrow[out=160, in=200, loop, distance=15mm, "H"']
& {(Z,\delta+\beta)} \arrow[l, shift left=0.8, "I"]
\end{tikzcd}\]
where
\[
  \beta=\pi\alpha(1+h\alpha)^{-1}i,\quad
  \Pi=\pi(1+\alpha h)^{-1},\quad
  H=(1+h\alpha)^{-1}h,\quad
  I=(1+h\alpha)^{-1}i .
\]
\end{lemma}

Invertibility of $1+h\alpha$ is shown by convergence of $(1+h\alpha)^{-1}=\sum_{n\ge0}(h\alpha)^n$, taken with respect to the $U$-adic (or chiral) topology. We refer the reader to \cite[Section~3.5]{CZZ24} for the details.

\begin{remark}[{\cite[Remark~3.8]{CZZ24}}]\label{rem:hpt}
The hypothesis $h^2=0$ may be dropped. Even when $h^2\neq0$, the same formulas make $\Pi$ and $I$ chain homotopy equivalences with $\Pi\circ I\simeq\mathrm{id}$ via $K=\Pi\circ h\circ I$ by \cite{Mar01}, \cite[Corollary~4.10]{Hog19} and \cite[Section~2.4]{Cra04}. This relaxation is what the truncation uses, since its homotopy $h^1$ does not satisfy $h^2=0$.
\end{remark}

Now we return to the $\mathbb{E},\mathbb{F},\mathbb{J},\mathbb{M}$ surgery model of Section~\ref{subsec:efmj}.

\subsection{Truncation}
\label{subsec:trunc}

Our argument follows \cite[Section~10]{CZZ24}. The knot surgery maps are replaced by the link surgery maps.

First, we recall the link Floer complex in Section~\ref{sec:linkfloer}. In our case, the link Floer complex has a certain Alexander support. 

\begin{lemma}\label{lem:whitehead-gen-box}
Let $L$ be an $n$-component link and $Wh^+_j(L)$ denote the link obtained by positively Whitehead doubling the $j$th component. Then the link Floer complex $\mathcal{CFL}(Wh^+_j(L))$ in \cite[Section~9]{CZZ24} is freely generated by generators $x$ with $A_j(x)\in\{-1,0,1\}$ over $R_n$.
\end{lemma}
\begin{proof}
We consider the Alexander grading of Equation~\eqref{eq:Aabs}. For the positive Whitehead pattern with $n=0$ and $l=\operatorname{lk}(\mu,P)=0$. The Alexander grading of $Wh^+_j(L)$ on such a generator is
\(  A_j(y\otimes c)=r,\)
where $r$ is the $P$-coordinate of $c$ in the pattern module. Therefore, we only need to consider the $P$-coordinate of the positive Whitehead pattern. It is easy to find that the generators in $\mathcal{C_t}$ and $\mathcal{S}$ have $P$-coordinate $r\in\{-1,0,1\}$. Therefore, $\mathcal{CFL}(Wh^+_j(L))$ is freely generated by generators $x$ with $A_j(x)\in\{-1,0,1\}$ over $R_n$.
\end{proof}

\begin{remark}
    For the crawling Casson handle attaching to the slice disk, we can always choose the $N$ such that at the $N-1$ stage, $L^{N-1}$ is an $n$-component link, and $L^{N}=Wh^+(L^{N-1})$. Therefore, $\mathcal{CFL}(L^i)$ for $i\ge N$ is freely generated by generators $x$ with $A_j(x)\in\{-1,0,1\}$. Indeed, all the sublinks of $\mathcal{CFL}(L^i)$ for $i\ge N$ have the same property.
\end{remark}

Now we begin to prove the homotopy equivalence for edge maps, which is close to the truncation theorem.

\begin{lemma}\label{lem:linkstab}
Let $L\subset S^3$ be a link as above $L^{i}$ for $i\ge N$. Then for each component $K_i$ and each sublink $M\subseteq L$ not containing $K_i$, the link surgery edge map
\[
  \varphi^{K_i}\colon \mathfrak{A}^-(L\setminus M,\psi_M(\mathbf s))\longrightarrow
  \mathfrak{A}^-(L\setminus(M\cup K_i),\psi_{M\cup K_i}(\mathbf s))
\]
is a chain homotopy equivalence when $s_i\ge1$, where
\[
  \psi_M(\mathbf s)_i \;=\; s_i-\frac{\lk(K_i,M)}{2},
  \qquad K_i\subseteq L\setminus M.
\]
Similarly, $\varphi^{-K_i}$ is a chain homotopy equivalence when $s_i\le-1$.
\end{lemma}

\begin{proof}
By \cite[Equation~(100)]{MO10}, $\varphi^{K_i}=D^{K_i}\circ I^{K_i}$. The descent map $D^{K_i}$ drops a single component, hence is an edge descent map. When $D^{K_i}$ is an edge descent map, it is a chain homotopy equivalence induced by Heegaard moves by \cite[Section~4, Examples~8.10 and~9.1]{MO10}. It remains to show the inclusion $I^{K_i}$ is a homotopy equivalence for $s_i\ge1$. Then $s_i\le-1$ is symmetric with the opposite orientation.

We can write \[I^{K_i}\colon \mathfrak{A}^-(L\setminus M,\psi_M(\mathbf s))\hookrightarrow
\mathfrak{A}^-(L\setminus M,\psi_M(\mathbf s)|_{s_i=+\infty}).\]
By \cite[Equation~(24)]{MO10}, under the identification \(U_i=W_iZ_i\), we have,
\[
  I^{K_i}(x)=U_i^{\max(A_i(x)-s_i,\,0)}\,x.
\]

Note that $\mathcal{CFL}(L\setminus M)$ is freely generated by generators $x$ with $A_i(x)\in\{-1,0,1\}$ by Lemma~\ref{lem:whitehead-gen-box}. The generalized complexes $\mathfrak{A}^-(L\setminus M,\psi_M(\mathbf s))$ are free over \(\F[U_1,\dots,U_n]\) as well. For $s_i\ge1$, we have $\max(A_i(x)-s_i,0)=0$ and $I^{K_i}(x)=x$. Thus $I^{K_i}$ is the identity on free basis, in particular a chain homotopy equivalence. Therefore $\varphi^{K_i}=D^{K_i}\circ I^{K_i}$ is a
chain homotopy equivalence. The case $s_i\le-1$ follows by the symmetric argument with the opposite orientation.
\end{proof}

\begin{remark}\label{rem:freeness}
In \cite{MO10} the generalized link Floer complex is not free in general. Meanwhile, we only consider \emph{link-minimal diagrams} since for link $L$ there are always link-minimal diagrams. 
\end{remark}

Then we define the truncated support for the pattern as below,
\[
  N_P:=\min\left\{\,Q\in\Z+\tfrac{\lk(\mu,P)}{2}\ :\
  \begin{array}{@{}l@{}}
    L_\sigma\colon\mathcal C_q\to\mathcal S\ \text{and}\
    L_\tau\colon\mathcal C_{-q}\to\mathcal S\\[2pt]
    \text{are homotopy equivalences for all }q\ge Q
  \end{array}
  \right\}.
\]
Here $\mathcal C_q$ are the pattern staircases and $L_\sigma,L_\tau$ the pattern maps of Section~\ref{subsec:efmj}. $N_P$ depends only on the pattern. For the Whitehead pattern, $N_P=1$, see \cite[Section~6 and~10]{CZZ24}.

Before proving the truncation theorem, we prove several lemmas. In the following lemmas we remind the reader that $(s,t)$ takes values in
\[
  \mathbb H(P)=\Bigl(\Z+\tfrac12\Bigr)\times
  \Bigl(\Z+\tfrac{\lk(\mu,P)-1}{2}\Bigr),
\]
while $N_P$ is as defined above. Consequently
\[
  s-g_j\text{ , } t-N_P\ \in\ \tfrac12+\Z.
\]
Now we prove the following lemma.

\begin{lemma}\label{lem:link104}
Let $L\subset S^3$ be a link as above $L^{i}$ for $i\ge N$. Assume that $g_j=1$ and $N_P$ be as fixed above. If $s>g_j$, then
\[
  \Phi^{K_j}\colon E_{s,t}\to J_{t},\quad
  \Phi^{-K_j}\colon E_{-s,t}\to J_{t-1},\quad
  \Phi^{K_j}\colon F_{s-1,t}\to M,\quad
  \Phi^{-K_j}\colon F_{-s,t}\to M
\]
are homotopy equivalences. If $t>N_P$, then
\[
  \Phi^{\mu}\colon E_{s,t}\to F_{s,t},\quad
  \Phi^{-\mu}\colon E_{s,-t}\to F_{s-1,t},\quad
  \Phi^{\mu}\colon J_{t-1}\to M,\quad
  \Phi^{-\mu}\colon J_{-t}\to M
\]
are homotopy equivalences.
\end{lemma}

\begin{proof}
This follows quickly from our description of the complexes $E_{s,t}, F_s, J_t, M$ and the length-$1$ maps between them.

For example, consider the map $\Phi^{K_j}\colon E_{s,t}\to J_t$. When $s>g_j$, $E_{s,t}$ is obtained by replacing each generator of $\mathcal{CFL}(L)$ by a copy of $\mathcal{C}_{t+\frac12}$. An arrow of the differential on $\mathcal{CFL}(L)$ weighted by $Z_j^aW_j^b$ is replaced by an arrow weighted by $U_j^b$. The variables $W_i,Z_i$ for $i\ne j$ pass through unchanged. We can therefore identify
\[
  E_{s,t}=A^{(j)}_{s-\frac12}(L)^{\F[U_j]}\boxtimes{}_{\F[U]}\mathcal{C}_{t+\frac12}^{\F[W,Z]},
\]
where the left $\F[U]$-action on $\mathcal{C}_{t+\frac12}$ is given by $\delta^1_2(U,\mathbf{x})=\mathbf{x}\otimes U$ for all $\mathbf{x}$, and the box product identify $U_j$ to $U$. Note that $J_t$ also has the description
\[
  J_t=B_j(L)^{\F[U_j]}\boxtimes{}_{\F[U]}\mathcal{C}_{t+\frac12}^{\F[W,Z]}.
\]
From the description of the pattern morphisms in \cite[Section~9.3]{CZZ24}, we have
\[
  \Phi^{K_j}=\varphi^{K_j}\otimes\mathrm{id}_{\mathcal{C}_{t+\frac12}}.
\]
Since
\[
  \varphi^{K_j}\colon A^{(j)}_{s-\frac12}(L)\to B_j(L)
\]
is a homotopy equivalence for $s>g_j$ by Lemma~\ref{lem:linkstab}, $\Phi^{K_j}$ is homotopy equivalence as well. The remaining statements about $\Phi^{K_j}$ and $\Phi^{-K_j}$ are proven in a similar fashion.

The statements about $\Phi^{\pm\mu}$ are proved in the same manner, using that
\[
  L_\sigma\colon\mathcal{C}_{t'}\to\mathcal{S},\qquad L_\tau\colon\mathcal{C}_{-t'}\to\mathcal{S}
\]
are homotopy equivalences for $t'\ge N_P$.
\end{proof}

Note that for $t>N_P-1$, $L_\sigma$ (resp.\ $L_\tau$) is a homotopy equivalence. We can prove these cases in the same manner as \cite[Lemma 10.5]{CZZ24}.  

\begin{lemma}\label{lem:link105}
The maps
\[
  \Phi^{\mu}\colon E_{s,t}\to F_{s},
  \qquad
  \Phi^{-\mu}\colon E_{-s,-t}\to F_{-s}
\]
are homotopy equivalences if $s>g_j$ and $t>N_P-1$. The maps
\[
  \Phi^{K_j}\colon E_{s,t}\to J_{s,t},
  \qquad
  \Phi^{-K_j}\colon E_{-s,-t}\to J_{-s,-t-1}
\]
are homotopy equivalences whenever $s>g_j-1$ and $t>N_P$. In particular, the maps
\[
  \Phi^{\mu}\colon E_{s,\,N_P-\frac12}\to F_{s},
  \qquad
  \Phi^{-\mu}\colon E_{-s,\,-N_P+\frac12}\to F_{-s}
\]
are homotopy equivalences whenever $s>g_j$.
\end{lemma}

To show that the homotopy equivalences needed in the truncation process converge, we require the following lemmas concerning the coefficients of the length $1$ maps $\Phi^{\mu}, \Phi^{-\mu}, \Phi^{K_j}, \Phi^{-K_j}$.

\begin{lemma}\label{lem:link106}
Suppose that $t>N_P+1$, the maps
\[
  \Phi^{-\mu}\colon E_{s,t}\to F_{s-1},\quad
  \Phi^{-\mu}\colon J_{t-1}\to M,\quad
  \Phi^{\mu}\colon E_{s,-t}\to F_{s-1},\quad
  \Phi^{\mu}\colon J_{-t}\to M
\]
have image in $F_{s-1}\otimes(U)$, $M\otimes(U)$, $F_{s-1}\otimes(U)$, $M\otimes(U)$
respectively for every $s$.

Suppose that $s>g_j+1$, the maps
\[
  \Phi^{K_j}\colon E_{-s,t}\to J_{t-1},\quad
  \Phi^{-K_j}\colon E_{s,t}\to J_{t-1},\quad
  \Phi^{K_j}\colon F_{-s}\to M,\quad
  \Phi^{-K_j}\colon F_{s-1}\to M
\]
have image in $J_{t-1}\otimes(U)$, $J_{t-1}\otimes(U)$, $M\otimes(U)$, $M\otimes(U)$
respectively for every $t$.
\end{lemma}

\begin{proof}
We consider $\Phi^{-\mu}\colon E_{s,t}\to F_{s-1}$ for $t>N_P+1$. Then the others are similar and follow quickly from our proof. Since $t-N_P\in\tfrac12+\mathbb Z$, the condition $t>N_P+1$ gives $t-\tfrac12\ge N_P+1$. The complex $E_{s,t}$ has the pattern part $\mathcal C_{t\pm1/2}$. In this range, the higher terms $h_{\tau,Z}$, $h_{\tau,W}$ do not contribute, so $L_\tau\colon\mathcal C_r\to \mathcal{S}$ contributes image and $r=t-\tfrac12\ge N_P+1$. The surgery algebra relation in Section~\ref{subsec:bordered} shows that
\[
  L_\tau\circ L_Z=L_{UT}\circ L_\tau.
\]
Note that $L_Z\colon\mathcal C_{r-1}\to\mathcal C_r$
is an isomorphism for $r-1\ge N_P$. We have $L_\tau=L_{UT}\circ L_\tau\circ L_Z^{-1}$. Hence \[\operatorname{im}(L_\tau)\subseteq(UT)\cdot \mathcal{S}\subseteq(U)\cdot \mathcal{S}.\] So $\operatorname{im}\Phi^{-\mu}\subseteq F_{s-1}\otimes(U)$.
The negative statement follows in the same way.

Now we consider $\Phi^{-K_j}\colon E_{s,t}\to J_{t-1}$ for $s>g_j+1$. By \cite[Equation~(24)]{MO10},
\[
  I^{-K_j}(x)=U_j^{\max(s-A_j(x),\,0)}\,x.
\]
If $s\ge g_j+1$, then $s-A_j(x)\ge1$ for every basis generator $x$ by Lemma~\ref{lem:whitehead-gen-box}. So $I^{-K_j}$ is divisible by $U_j$. The descent map $D^{-K_j}$ is $U_j$-linear and chain homotopy equivalence, thus cannot decrease $U_j$-divisibility. Moreover, boxing with the pattern factor converts $U_j$ into $U$ of the satellite complex by \cite[Section~9.2]{CZZ24}. Hence $\operatorname{im}\Phi^{-K_j}\subseteq(U)$. The other statement is symmetric.
\end{proof}

We are now ready to state the truncation theorem.

\begin{theorem}\label{thm:linktrunc}
Let $L\subset S^3$ be a link with $n$ components as above $L^{i}$ for $i\ge N$ with $g_j=1$. Let
$K_j$ be the satellited component, $P$ the pattern, and $N_P$ as defined above. Then $\mathbb X(P,L,0)^R$ is homotopy equivalent to the type-D module consisting of
\[
\left(\bigoplus_{\substack{(s,t)\in\mathbb H(P)\\ -g_j<s<g_j\\ -N_P<t<N_P}} E_{s,t}\right)
\oplus
\left(\bigoplus_{\substack{(s,t)\in\mathbb H(P)\\ -g_j<s<g_j-1\\ -N_P<t<N_P}} F_{s,t}\right)
\oplus
\left(\bigoplus_{\substack{(s,t)\in\mathbb H(P)\\ -g_j<s<g_j\\ -N_P-1<t<N_P}} J_{s,t}\right)
\oplus
\left(\bigoplus_{\substack{(s,t)\in\mathbb H(P)\\ -g_j<s<g_j-1\\ -N_P-1<t<N_P}} M_{s,t}\right),
\]
with all maps $\Phi^{\pm K_j},\Phi^{\pm\mu},\Phi^{\pm K_j,\pm\mu}$ between them as in
$\mathbb X(P,L,0)^R$.
\end{theorem}

\begin{proof}
We focus on framing $0$ and use the $U$-adic topology (the chiral topology works identically) in \cite[Section~3.5]{CZZ24}.

We describe the truncation in several steps. Firstly, let $h_0=\ell_0=g_j+2$, we describe complexes $\mathfrak L$, $\mathfrak C$ and $\mathfrak R$ whose underlying spaces are as follows:
\[
\mathfrak L=\Bigl(\bigoplus_{s<-\ell_0}E_{s,t}\Bigr)\oplus
\Bigl(\bigoplus_{s<-(\ell_0-1)}F_{s,t}\Bigr)\oplus
\Bigl(\bigoplus_{s<-\ell_0}J_{s,t}\Bigr)\oplus
\Bigl(\bigoplus_{s<-(\ell_0-1)}M_{s,t}\Bigr),
\]
\[
\mathfrak C=\Bigl(\bigoplus_{-\ell_0<s<h_0}E_{s,t}\Bigr)\oplus
\Bigl(\bigoplus_{-(\ell_0-1)<s<h_0-1}F_{s,t}\Bigr)\oplus
\Bigl(\bigoplus_{-\ell_0<s<h_0}J_{s,t}\Bigr)\oplus
\Bigl(\bigoplus_{-(\ell_0-1)<s<h_0-1}M_{s,t}\Bigr),
\]
\[
\mathfrak R=\Bigl(\bigoplus_{h_0<s}E_{s,t}\Bigr)\oplus
\Bigl(\bigoplus_{h_0-1<s}F_{s,t}\Bigr)\oplus
\Bigl(\bigoplus_{h_0<s}J_{s,t}\Bigr)\oplus
\Bigl(\bigoplus_{h_0-1<s}M_{s,t}\Bigr).
\]
 
We equip $\mathfrak L$, $\mathfrak C$ and $\mathfrak R$ with the differentials induced by the natural components of the
differential on $\mathbb{X}(P, L, 0)$. We observe that the complex $\mathbb{X}(P, L, 0)$ can be described as
\[
\mathfrak L\stackrel{g}{\longleftarrow} \mathfrak{C} \stackrel{f}{\longrightarrow} \mathfrak{R}
\]
for some type-\(D\) morphisms $f$ and $g$. To show $\mathbb{X}(P, L, 0)\simeq \mathfrak{C}$, it is therefore sufficient to
show that $\mathfrak L$ and $\mathfrak R$ are contractible. We begin by showing that $\mathfrak R$ is contractible.

We now use the homological perturbation lemma for chain complexes.

We write the differential on
$\mathfrak R$ as $d^1+\alpha^1$, where $d^1$ is the sum of the internal differentials and the maps $\Phi^{K_j}$, and $\alpha^1$ is all of the remaining differentials. By Lemma~\ref{lem:link104}, $(\mathfrak R,d^1)$ is contractible.
Let $h^1$ be a null-homotopy of the identity for $d^1$, and apply Lemma~\ref{lem:hpt} with $Z=0$, so $\pi=i=0$. Note that $(h^1)^2\neq0$ is allowed. Note $h^1$ has components $J_{s,t}\to E_{s,t}$ and $M_{s,t}\to F_{s,t}$, and possibly components preserving $E_{s,t},F_{s,t},J_{s,t},M_{s,t}$.

We define an increasing filtration $\mathcal F$ on $\mathfrak R$ valued in $\{0,1\}\times\mathbb Q$ with the lexicographic ordering, placing $E_{s,t},J_{s,t}$ at level $(0,s)$ and $F_{s,t},M_{s,t}$ at $(1,s)$.

We consider $\sum_{k\ge0}(h^1\alpha^1)^k$. We claim that for any $m>0$, there is $n_0$ such that if $k>n_0$ then $(h^1\alpha^1)^k$ has image in $(U^m)$. Note that $h^1$ preserves $\mathcal F$, and $\alpha$ does not decrease $\mathcal{F}$. We observe that on $\mathfrak R$, the only $\alpha$-arrows which do not increase the $\{0,1\}$-component are $\Phi^{-K_j}$. Hence in any contributing sequence at most one of the $\alpha$-arrows is a map other than $\Phi^{-K_j}$. Since $\mathfrak R$ is supported in $s>g_j+2$ and $\alpha$-arrows decrease $s$-coordinate at most $1$, every $\Phi^{-K_j}$ on $\mathfrak R$ has image in $(U)$ by Lemma~\ref{lem:link106}. 

Thus, with at least $k-1$ such arrows, $(h^1\alpha^1)^k$ has image in $(U^{k-1})$. Now we take $n_0=m+1$, then $\sum_{k\ge0}(h^1\alpha^1)^k$ has image in $(U^m)$ for $k>n_0$. So the series converges $U$-adically. $\mathfrak R$ is contractible. $\mathfrak L$ is symmetric.

Next, we truncate $\mathfrak{C}$ in the direction of the t-coordinate. We define
\[
\mathfrak C^+=\Bigl(\bigoplus_{\substack{-\ell_0<s<h_0\\ t>N_P}}E_{s,t}\Bigr)\oplus
\Bigl(\bigoplus_{\substack{-(\ell_0-1)<s<h_0-1\\ t>N_P}}F_{s,t}\Bigr)\oplus
\Bigl(\bigoplus_{\substack{-\ell_0<s<h_0\\ t>N_P}}J_{s,t}\Bigr)\oplus
\Bigl(\bigoplus_{\substack{-(\ell_0-1)<s<h_0-1\\ t>N_P}}M_{s,t}\Bigr),
\]
\[
\mathfrak C_a=\Bigl(\bigoplus_{\substack{-\ell_0<s<h_0\\ -N_P<t<N_P}}E_{s,t}\Bigr)\oplus
\Bigl(\bigoplus_{\substack{-(\ell_0-1)<s<h_0-1\\ -N_P<t<N_P}}F_{s,t}\Bigr)\oplus
\Bigl(\bigoplus_{\substack{-\ell_0<s<h_0\\ -N_P-1<t<N_P}}J_{s,t}\Bigr)\oplus
\Bigl(\bigoplus_{\substack{-(\ell_0-1)<s<h_0-1\\ -N_P-1<t<N_P}}M_{s,t}\Bigr),
\]
\[
\mathfrak C^-=\Bigl(\bigoplus_{\substack{-\ell_0<s<h_0\\ t<-N_P}}E_{s,t}\Bigr)\oplus
\Bigl(\bigoplus_{\substack{-(\ell_0-1)<s<h_0-1\\ t<-N_P}}F_{s,t}\Bigr)\oplus
\Bigl(\bigoplus_{\substack{-\ell_0<s<h_0\\ t<-N_P-1}}J_{s,t}\Bigr)\oplus
\Bigl(\bigoplus_{\substack{-(\ell_0-1)<s<h_0-1\\ t<-N_P-1}}M_{s,t}\Bigr).
\]

We equip each of these complexes with the differential induced by the natural components of the differential on $\mathbb{X}(P, L, 0)$. We observe that $\mathfrak{C}$ decomposes as
\[
\mathfrak C^+\stackrel{\xi^1}{\longrightarrow} \mathfrak{C_a} \stackrel{\zeta^1}{\longleftarrow} \mathfrak{C^-}
\]
for some type-D morphisms $\xi^1$ and $\zeta^1$. To show $\mathbb{X}(P, L, 0)\simeq \mathfrak{C_a}$, it is therefore sufficient to
show that $\mathfrak C^-$ and $\mathfrak C^+$ are contractible. We show that $\mathfrak C^+$ is contractible.

On $\mathfrak C^+$, the $\mu$-maps are homotopy equivalences for $t>N_P$ by Lemma~\ref{lem:link104}. We can write the differential on $\mathfrak C^+$ as $d^1+\alpha^1$, where
$d^1=\partial_{\mathrm{int}}+\Phi^{\mu}$, and $\alpha$ is all of the remaining differentials. So we can first deformation retract $(\mathfrak C^+,d^1)$ onto the mapping cone
\[
  \mathrm{Cone}\Bigl(\Phi^{K_j}\colon
  \bigoplus_{N_P<t}E_{h_0-\frac12,\,t}\to
  \bigoplus_{N_P<t}J_{h_0-\frac12,\,t}\Bigr)
\]
of $s=h_0-\frac12$. 

Let $h^1$ denote the homotopy. The map $h^1$ acts by the inverse of $\Phi^\mu$ in this range. We claim that the series $\sum_{k=0}^{\infty}(\alpha^1\circ h^1)^k$ converges. In fact, we claim that $(\alpha^1\circ h^1)^k=0$ for large $k$. We can see this by the following filtration argument. We endow the space of the complex with a filtration over $\{0,1\}\times\mathbb Q$, equipped with the lexicographic ordering. We put $E_{s,t}$ and $F_{s,t}$ in filtration level $(1,s)$, and we put $J_{s,t}$ and $M_{s,t}$ in filtration level $(0,s)$. The map $h^1$ will have some components which move backwards along some $\Phi^\mu$ via homotopy inverses, and also some components which preserve the $E_{s,t},F_{s,t},J_{s,t},M_{s,t}$. In particular, $h^1$ preserves the filtration level. 

We consider the components of a summand $(\alpha^1\circ h^1)^k$. We can think of these as contributed by a sequence of $\alpha$-arrows and $h$-arrows (an $\alpha$-arrow means a component of the map $\alpha^1$, while an $h$-arrow means a component of the map $h^1$). Note that in such a sequence, at most one $\alpha$-arrow can lower the $\{0,1\}$ filtration level. On the other hand, $\mathfrak C^+$ is supported in the range $\{0,1\}\times\{-\ell_0+\frac12,\dots,h_0-\frac12\}$, the filtration takes only $2(h_0+\ell_0)$ values, and $(\alpha^1\circ h^1)^k=0$ for $k>2(h_0+\ell_0)-1$.

Applying the homological perturbation lemma~\ref{lem:hpt} for chain complexes, we obtain an induced perturbation $\beta^1$ on the complex in
\[
  \mathrm{Cone}\Bigl(\Phi^{K_j}\colon
  \bigoplus_{N_P<t}E_{h_0-\frac12,\,t}\to
  \bigoplus_{N_P<t}J_{h_0-\frac12,\,t}\Bigr),
\] 
so that $\mathfrak C^+$ is homotopy equivalent to
this complex, perturbed by this $\beta^1$. The perturbation
$\beta^1$ consists only of some terms which send $E_{h_0-\frac12,\,t}$ to $J_{h_0-\frac12,\,t-1}$. In fact, this perturbation is straightforward to compute: since $h^1$ vanishes on the top row and $\alpha^1$ cannot raise $s$,
the transfer series collapses to its $m=0$ term, and it is given by
\[
  \beta^1=\Phi^{-K_j}.
\]
Therefore the complex $\mathfrak C^+$ is homotopy equivalent to the complex
\[
  E_{h_0-\frac12,\,N_P+\frac12}\xrightarrow{\Phi^{K_j}}
  J_{h_0-\frac12,\,N_P+\frac12}
  \xleftarrow{\beta^1}E_{h_0-\frac12,\,N_P+\frac32}
  \xrightarrow{\Phi^{K_j}}
  J_{h_0-\frac12,\,N_P+\frac32}\leftarrow\cdots .
\]
This complex is contractible since $\Phi^{K_j}$ is a homotopy equivalence by Lemma~\ref{lem:link105}, and each $\beta^1$ has image in the ideal $(U)$ by Lemma~\ref{lem:link106} (as $s=h_0-\frac12>g_j+1$). Now we contract inductively from $t_{\min}=N_P+\frac12$. Since each stage multiplies the maps crossing it by at least one power of $U$, the infinite composition converges in the $U$-adic topology. We conclude that $\mathfrak C^+$ is contractible. $\mathfrak C^-$ is symmetric. Thus $\mathfrak C\simeq\mathfrak C_a$.

Finally we remove the two finite extra complexes. Note that surgery arrow raises $s$, we can describe the complex as
\[
\mathfrak C_0=\Bigl(\bigoplus_{\substack{-g_j<s<g_j\\ -N_P<t<N_P}}E_{s,t}\Bigr)\oplus
\Bigl(\bigoplus_{\substack{-g_j<s<g_j-1\\ -N_P<t<N_P}}F_{s,t}\Bigr)\oplus
\Bigl(\bigoplus_{\substack{-g_j<s<g_j\\ -N_P-1<t<N_P}}J_{s,t}\Bigr)\oplus
\Bigl(\bigoplus_{\substack{-g_j<s<g_j-1\\ -N_P-1<t<N_P}}M_{s,t}\Bigr),\]
\[
\mathcal B_+=\Bigl(\bigoplus_{g_j<s<h_0}E_{s,t}\Bigr)\oplus
\Bigl(\bigoplus_{g_j-1<s<h_0-1}F_{s,t}\Bigr)\oplus
\Bigl(\bigoplus_{g_j<s<h_0}J_{s,t}\Bigr)\oplus
\Bigl(\bigoplus_{g_j-1<s<h_0-1}M_{s,t}\Bigr),
\]
\[
\mathcal B_-=\Bigl(\bigoplus_{-\ell_0<s<-g_j}E_{s,t}\Bigr)\oplus
\Bigl(\bigoplus_{-(\ell_0-1)<s<-g_j}F_{s,t}\Bigr)\oplus
\Bigl(\bigoplus_{-\ell_0<s<-g_j}J_{s,t}\Bigr)\oplus
\Bigl(\bigoplus_{-(\ell_0-1)<s<-g_j}M_{s,t}\Bigr),
\]
with $t$ in the finite ranges of $\mathfrak C_0$. We equip each of these complexes with the differential induced by the natural components of the differential on $\mathbb{X}(P, L, 0)$.

On $\mathcal B_+$, we set $d^1=\partial_{\mathrm{int}}+\Phi^{K_j}$ and use the finite filtration $\mathcal F(E_{s,t})=\mathcal F(J_{s,t})=(1,t)$, $\mathcal F(F_{s,t})=\mathcal F(M_{s,t})=(0,t)$. Then $d^1$ preserves $\mathcal F$ and $\alpha^1$ strictly lowers it. Each graded piece is the cone of \[\Phi^{K_j}:F_{s,t}\to M_{s,t}, \text{ on 0,} \quad \text{and} \quad E_{s,t}\to J_{s,t}, \text{ on 1},\]
which is a homotopy equivalence by Lemma~\ref{lem:link104}.

As $\alpha^1$ strictly lowers $\mathcal F$, it vanishes on the lowest level, which is therefore a subcomplex with differential $d^1$. Hence the lowest filtration level is a contractible
subcomplex. Now we quotient it, and repeat the argument finitely many times. Then we can remove $\mathcal{B_+}$. The negative tail $\mathcal{B_-}$ is symmetric. Therefore, $\mathfrak C_a\simeq\mathfrak C_0$, completing our proof.
\end{proof}

In our case, we have $g_j=1$, $\text{surgery framing}=0$, $N_P=1$. We can consider only finitely many direct summands by the truncation.

\begin{corollary}\label{cor:g1n0N32}
Let $g_j=1$, $\text{surgery framing}=0$ and $N_P=1$, for Whitehead pattern $\lk(\mu,P)=0$. Then $\mathbb X(P,L,0)^{R_n}$ is homotopy equivalent to the type-D module over $R_n=\F[W_1,Z_1,\dots,W_n,Z_n]$ consisting of
\[
\left(\bigoplus_{\substack{s\in\{-\frac12,\frac12\}\\
t\in\{-\frac12,\frac12\}}} E_{s,t}\right)
\oplus
\left(\bigoplus_{\substack{s=-\frac12\\
t\in\{-\frac12,\frac12\}}} F_{s,t}\right)
\oplus
\left(\bigoplus_{\substack{s\in\{-\frac12,\frac12\}\\
t\in\{-\frac32,-\frac12,\frac12\}}} J_{s,t}\right)
\oplus
\left(\bigoplus_{\substack{s=-\frac12\\
t\in\{-\frac32,-\frac12,\frac12\}}} M_{s,t}\right),
\]
with all maps $\Phi^{\pm K_j},\Phi^{\pm\mu},
\Phi^{\pm K_j,\pm\mu}$ between them as in $\mathbb X(P,L,0)^{R_n}$. 
\end{corollary}

\section{Uniform grading bound}\label{sec:bound}

We now consider the truncation summands from the last subsection, and find the uniform grading bound of the link Floer complex.

The total differential of the hypercube lowers the grading \(\mathrm{gr}^{\mathbf{abs}}_{\mathbf w}\) by one. Thus a homogeneous cycle cannot have grading greater than the maximum grading of its generator.

Hence when we consider $\mathcal{CFL}$ after computing the 2-dimensional hypercube $\mathbb{E,F,M,J}$, no cycle in $\mathcal{CFL}$ represents a homology class above the highest absolute grading occurring in the truncation summands. We have
\[
  \operatorname{max} \mathrm{gr}_{\mathbf{w}}^{\mathrm{abs}} (\mathcal{CFL}(\Wh(L)))
  \ \le\ \max_{b\in\mathfrak C_0}\mathrm{gr}_{\mathbf{w}}^{\mathrm{abs}}(b),
\]
where the absolute Maslov gradings are those fixed by the shift $d-|\varepsilon|$ of \cite[(9.4)]{CZZ24}. Now we begin our discussion. Here we claim the following statement. 

\begin{theorem}\label{thm:cflbound}
Let $L_n\subset S^3$ be an $n$-component boundary link, with $L_n=Wh^+(L')$ for some $n$-component boundary link. Assume that each component of $L_n$ is an iterated Whitehead double of non-trivial slice knot. Then there is a constant $P_n(L_n)$, depending only on $L_n$, such that
\[
  \operatorname{max}(\mathrm{gr}_{\mathbf{w}}^{\mathrm{abs}}(\mathcal{CFL}(\Wh^{+,m}(L_n))))\ \le\ P_n(L_n)
  \qquad\text{for all }m\ge0.
\]
\end{theorem}

We recall the construction of crawling Casson handle in definition~\ref{def:crawling}. For each crawling Casson handle, there exists some $N$ such that for $i>N$, the boundary can be obtained by $\mathbf{0}$-surgery on an $n$-component link $L$, or the iterated positive Whitehead double over each component. The proof proceeds by induction on the number of link components. The induction begins with knots as $1$-component link.

\begin{proposition}\label{prop:knotbase}
Let $K\subset S^3$ be a non-trivial slice knot. There is a constant
$P_1(K)$, depending only on $K$ and independent of $m$, such that
\[
  max (\mathrm{gr}_{\mathbf{w}}^{\mathrm{abs}}(\mathcal{CFK}(\Wh^{+,m}(K)))) \le\ P_1(K)
  \qquad\text{for all }m\ge0 .
\]
\end{proposition}

\begin{proof}
By Hedden's formula \cite[Theorem~1.2]{Hed07} the knot Floer homology of $\Wh(K)$ is expressed through the filtered complexes $\mathcal F(K,i)$. \cite[Proposition~6.1]{EHL26} shows that $\mathcal{CFK}(\Wh^{+,m}(K))$ splits as a single generator $x$ in Maslov and Alexander grading zero together with $1\times1$ boxes whose top is governed by $b(K)=\max\{k\mid \widehat{\HFK}^{\mathrm{red}}_k(K)\ne0\}-1$ for all $m\ge1$. Therefore, $P_1(K)=\max\{0,b(K)+1\}$ depends on $K$ uniformly in $m$.
\end{proof}

We assume that for each $n-1$-components, boundary link $L_{n-1}$, with each component is iterated Whitehead double over the same non-trivial slice knot, there is a constant $P_{n-1}(L_{n-1})$, depending only on $L_{n-1}$ and independent of $m$, such that
\[
  max (\mathrm{gr}_{\mathbf{w}}^{\mathrm{abs}}(\mathcal{CFL}(\Wh^{+,m}(L_{n-1})))) \le\ P_{n-1}(L_{n-1})
  \qquad\text{for all }m\ge0 .
\]

Now for each $n$-components, boundary link $L_{n}$, with each component is iterated Whitehead double over the same non-trivial slice knot, all the $n-1$-components sublink of $L_{n}$ or $\Wh^{+,m}(L_{n})$ can be regarded as $L_{n}\backslash K_i $ or $\Wh^{+,m}(L_{n}\backslash K_i)$ for $1\le i\le n$.

Hence by the inductive hypothesis, there are constants $P_{n-1}(L_{n}\backslash K_i)$ for $1\le i\le n$, depending only on $L_{n}\backslash K_i$ and independent of $m$, such that
\[
  max (\mathrm{gr}_{\mathbf{w}}^{\mathrm{abs}}(\mathcal{CFL}(\Wh^{+,m}(L_{n}\backslash K_i)))) \le\ P_{n-1}(L_{n}\backslash K_i)
  \qquad\text{for all }m\ge0\text{ and } 1\le i\le n.
\]

Let $C_B:= \max\limits_{1 \le i \le n}(P_{n-1}(L_{n}\backslash K_i))$, then $C_B$ is only depend on $L_n$ and is the uniform upper bound of $\mathcal{CFL}$ for all the $n-1$-components sublink of $L_{n}$ or $\Wh^{+,m}(L_{n})$.

Recall that we have finite direct summand by truncation. Firstly, we consider the contribution of upper bound from the blocks $J$ and $M$,
\[
\left(\bigoplus_{\substack{s\in\{-\frac12,\frac12\}\\
t\in\{-\frac32,-\frac12,\frac12\}}} J_{s,t}\right)
\oplus
\left(\bigoplus_{\substack{s=-\frac12\\
t\in\{-\frac32,-\frac12,\frac12\}}} M_{s,t}\right).
\]

For surgery framing is $0$ and Whitehead pattern, $l=\ell k(\mu,P)=0$, the absolute Maslov grading \eqref{eq:grw} is
\begin{equation}\label{eq:grwJM}
  \mathrm{gr}_{\mathbf{w}}^{\mathrm{abs}}
  =\mathrm{gr}_{\mathbf{w}}+d(s,t)-|\varepsilon|,
  \qquad
  d(s,t):=1-\tfrac12(1+2t)(1+2s),
\end{equation}
with $|\varepsilon|=1$ on $J$ and $|\varepsilon|=2$ on $M$. Because of tensor product, the internal grading $\mathrm{gr}_{\mathbf{w}}$ of a generator is equal to the grading of element from companion plus the grading of element from pattern. On $J$ and $M$, the companion part is $B_j(L)=\mathcal{CFL}(L\setminus K_j)\otimes\F[T,T^{-1}]$. By the inductive hypothesis
\begin{equation}\label{eq:companionbound}
  \operatorname{max} gr( B_j(L))
  =\operatorname{max} gr(\mathcal{CFL}(L\setminus K_j))
  \le P_{n-1}(L_n\setminus K_j)\le C_B .
\end{equation}
The pattern factors are the free staircases $\mathcal{C}_{t+1/2}$ and the module
$\mathcal{S}$. By figure~\ref{fig-whitehead} and \cite[Section~11.3]{CZZ24}, $\mathcal{S}$ has a single generator of
$\mathrm{gr}_{\mathbf{w}}=0$, while
$\mathcal{C}_{-1}$ and $\mathcal{C}_{1}$ are single generators of
$\mathrm{gr}_{\mathbf{w}}=-2$ and $0$, and $\mathcal{C}_0$ is a staircase with maximal grading generator of $\mathrm{gr}_{\mathbf{w}}=0$. Thus
\begin{equation}\label{eq:patterntop}
  \operatorname{max} gr_{\mathbf{w}}(\mathcal{C}_{-1})=-2,\quad
  \operatorname{max} gr_{\mathbf{w}}(\mathcal{C}_{0})=0,\quad
  \operatorname{max} gr_{\mathbf{w}}(\mathcal{C}_{1})=0,\quad
  \operatorname{max} gr_{\mathbf{w}}(\mathcal{S})=0 .
\end{equation}

\begin{lemma}\label{lem:JMbound}
The direct summands $J$ and $M$ of the truncated $\mathfrak{C}_0$ satisfy
\[
  \max_{b\in J\cup M}\operatorname{gr}_{\mathbf{w}}^{\mathrm{abs}}(b)\ \le\ C_B .
\]
In particular this bound is independent of $m$.
\end{lemma}

\begin{proof}
By \eqref{eq:grwJM}--\eqref{eq:patterntop}, a generator of $J_{s,t}=B_j(L)\boxtimes
\mathcal{C}_{t+1/2}$ (resp.\ $M_{s,t}=B_j(L)\boxtimes\mathcal{S}$) has absolute grading at most
\[
  \operatorname{max} gr_{\mathbf{w}}(B_j(L))+\operatorname{max} gr_{\mathbf{w}}(\text{Pattern})+d(s,t)-|\varepsilon|
  \ \le\ C_B+\operatorname{max} gr_{\mathbf{w}}(\text{Pattern})+d(s,t)-|\varepsilon| .
\]
It therefore suffices to check that $\operatorname{max} gr_{\mathbf{w}}(\text{Pattern})+d(s,t)-|\varepsilon|
\le 0$ on every direct summand. We can write the grading shift $\Delta:=\operatorname{max} gr_{\mathbf{w}}(\text{Pattern})+d(s,t)-|\varepsilon|$. Then for each truncation module, $\Delta$ can be computed as follows:
\[
\begin{array}{c|c|c|c|c}
  \text{Module} & \text{Pattern} & \operatorname{max}gr_{\mathbf{w}}(\text{Pattern}) & d(s,t)-|\varepsilon| & \Delta\\ \hline
  J_{-1/2,-3/2} & \mathcal{C}_{-1} & -2 & 1-1=0 & -2\\
  J_{-1/2,-1/2} & \mathcal{C}_{0}  & 0  & 1-1=0 & 0\\
  J_{-1/2,+1/2} & \mathcal{C}_{1}  & 0  & 1-1=0 & 0\\
  J_{+1/2,-3/2} & \mathcal{C}_{-1} & -2 & 3-1=2 & 0\\
  J_{+1/2,-1/2} & \mathcal{C}_{0}  & 0  & 1-1=0 & 0\\
  J_{+1/2,+1/2} & \mathcal{C}_{1}  & 0  & -1-1=-2 & -2\\
  M_{-1/2,t}\ (t=-3/2,-1/2,+1/2) & \mathcal{S} & 0 & 1-2=-1 & -1
\end{array}
\]
Note that $d(s,t)=1-\tfrac12(1+2t)(1+2s)$. Therefore, $\Delta\le 0$ in every case.

Hence $\operatorname{max}gr_{\mathbf{w}}^{\mathrm{abs}}(b)\le C_B$ for all \[b\in
\left(\bigoplus_{\substack{s\in\{-\frac12,\frac12\}\\
t\in\{-\frac32,-\frac12,\frac12\}}} J_{s,t}\right)
\oplus
\left(\bigoplus_{\substack{s=-\frac12\\
t\in\{-\frac32,-\frac12,\frac12\}}} M_{s,t}\right).
\]
Since $C_B=\max_i P_{n-1}(L_n\setminus K_i)$ depends only on $L_n$, the bound is independent of $m$.
\end{proof}

We now consider $F_{s,t}$. By truncation, \[F_{s,t}=A^{(j)}_0(L)\boxtimes\mathcal{S}\big[\min(2s+1,0),\min(0,-2s-1)\big],\]
at $s=-\tfrac12$, $t=-\tfrac12,+\tfrac12$. Since $s=-\tfrac12$, the pattern shift is $[0,0]$. Note that $\mathcal{S}$ has a single generator of $\mathrm{gr}_{\mathbf{w}}=0$ and $d(-\tfrac12,t)-|\varepsilon|=1-1=0$ in \eqref{eq:grwJM} \cite[Section~11.3]{CZZ24},
\[
  F_{-1/2,t}\ \cong\ A^{(j)}_0(L)\,[0].
\]

Let $C^{(j)}_a=C^{(j)}_a(L):=\operatorname{max} gr( A^{(j)}_0(L))$, the maximal absolute Maslov grading of the sublevel
$A^{(j)}_0(L)=\{A_j\le 0\}\subseteq\mathcal{CFL}(L)$.
Note that $C^{(j)}_a$ is not supplied by the inductive
hypothesis on sublinks, though we will show that $C^{(j)}_a$ has a uniform upper bound independent of $m$ in lemma~\ref{lem:stab}.

\begin{lemma}\label{lem:Fbound}
$F$ of $\mathfrak{C}_0$ satisfy
\[
  \max_{b\in F}\operatorname{gr}^{\mathrm{abs}}_{\mathbf{w}}(b)\le C^{(j)}_a.
\]
\end{lemma}

\begin{proof}
A generator of $F_{-1/2,t}$ is $y\otimes x$ with $y\in A^{(j)}_0(L)$ and $x$ the generator of $\mathcal{S}$. Its internal grading is
$\mathrm{gr}_{\mathbf{w}}(y)+\mathrm{gr}_{\mathbf{w}}(x)=\mathrm{gr}_{\mathbf{w}}(y)$. By \eqref{eq:grwJM} with $d-|\varepsilon|=0$,
\[
  \mathrm{gr}_{\mathbf{w}}^{\mathrm{abs}}(y\otimes x)=\mathrm{gr}_{\mathbf{w}}(y),
\]
so $\max_{b\in F}\operatorname{gr}_{\mathbf{w}}(b)\le C^{(j)}_a.$
\end{proof}

We now consider $E_{s,t}$. The generator of \[E_{s,t}=(\mathcal{CFL}(L)\boxtimes\mathcal{E}_{*,t})_{A_j=s}\] has the form $y\otimes W^{i_1}\otimes c$ or $y\otimes Z^{i_2}\otimes c$, where $y\in\mathcal{CFL}(L)$, $c$ a generator in the pattern module, and $W^i$ or $Z^j$ correspond to algebra weight by \cite[Section~9]{CZZ24}. The algebra weight for the "input" Alexander grading $r_{in}=A_j(y)$ of $y\in\mathcal{CFL}$ is
\[
  r_{\mathrm{in}}=A_j(y)=s+\tfrac12+i_1\ \ (\text{with } W^{i_1}),\qquad
  r_{\mathrm{in}}=A_j(y)=s-\tfrac12-i_2\ \ (\text{with }Z^{i_2}).
\]

By \eqref{eq:Aabs} and $n=0,l=0$, the Alexander grading in the $\mathcal{CFL}(Wh^+(L))$ is the $P$-coordinate $r'=r(c)$ of the generator in the pattern module. The Maslov grading shift is the fixed constant
\[
  \delta=\mathrm{gr}_{\mathbf{w}}(\text{Algebra weight})+\mathrm{gr}_{\mathbf{w}}(c)+d(s,t),
\]
with $\mathrm{gr}_{\mathbf{w}}(W^i)=-2i$, and $\mathrm{gr}_{\mathbf{w}}(Z^j)=0$.
Note that $d=1$ on $E_{-1/2,\pm1/2},E_{+1/2,-1/2}$ and $d=-1$ on $E_{+1/2,+1/2}$.

Let we assume that $L$ is the link in Lemma~\ref{lem:exhaustion} with $j$-th component $K_j$ has been operated by positive Whitehead double. The companion $\mathcal{CFL}(L)$ is finitely generated and free over $R_n=\F[W_1,Z_1,\dots,W_n,Z_n]$. We define
\begin{equation}\label{eq:defCr}
  C_r(L):=\max\bigl\{\mathrm{gr}_{\mathbf{w}}(y):y\in\mathcal{CFL}(L),\ A_j(y)=r\bigr\}.
\end{equation}
Now we would like to consider the contribution of the maximal grading from $\mathcal{CFL}(L)$.

\begin{lemma}\label{lem:lowslice}
Let $M:=\max\limits_{r\in\{-1,0,1\}}C_r(L)$, then \[C_r(L)\le M \text{ for } r\ge1 \quad\text{ and }\quad C_r(L)\le M-2(-1-r) \text{ for } r\le-1.\] Consequently, $C_{-1},C_0,C_1$ contribute the maximal Maslov grading.
\end{lemma}

\begin{proof}
Multiplication by $Z_j$ raises $A_j$ by $1$ and preserves $\mathrm{gr}_{\mathbf{w}}$, while $W_j$ lowers $A_j$ by $1$ and lowers $\mathrm{gr}_{\mathbf{w}}$ by $2$.

Note that $L$ is the link in Lemma~\ref{lem:exhaustion} with $j$-th component $K_j$ has been operated by positive Whitehead double. $\mathcal{CFL}(L)$ is free over $R$ and supported in Alexander grading $A_j\in\{-1,0,1\}$ since the support comes from the $P$-coordinate $r\in\{-1,0,1\}$ in pattern module. 

Therefore, for Alexander grading $r>1$, the generator can be realized as $Z_j^{i_1}$ acting on generator with $A_j\in\{-1,0,1\}$. Since $Z_j$ preserves $\mathrm{gr}_{\mathbf{w}}$, $C_r\le M$ for $r>1$. For Alexander grading $r<-1$, the generator can be realized as $W_j^{i_2}$ acting on generator with $A_j\in\{-1,0,1\}$ as well. Since $W_j$ lowers $\mathrm{gr}_{\mathbf{w}}$ by $2$, $C_r\le M-2(-1-r)$ for $r<-1$.

Thus the generators with $A_j\notin\{-1,0,1\}$ has Maslov grading at most $M$. $C_{-1},C_0,C_1$ contribute the maximal Maslov grading.
\end{proof}

Recall that the grading of pattern generators are: \[\mathbf{x}_{(-1,0)}\in\mathcal{C}_{-1}\quad (r',\mathrm{gr}_{\mathbf{w}})=(0,-2),\]
\[\mathbf{x}_{(1,0)}\in\mathcal{C}_{1}\quad (r',\mathrm{gr}_{\mathbf{w}})=(0,0),\]
\[\mathbf{x}_0,\mathbf{y}_0,\mathbf{z}_0\in\mathcal{C}_0\quad (r',\mathrm{gr}_{\mathbf{w}})=(1,0),(0,-1),(-1,-2).\]

Now we consider all the contributions to Maslov grading correspond to each Alexander grading $r'$. By \eqref{eq:Aabs}, we have Table~\ref{tab:contrib}.

\begin{table}[ht]
\centering
\begin{tabular*}{\textwidth}{@{\extracolsep{\fill}}cccccc@{}}
\toprule
$E_{s,t}$ & Algebra weight & $A_j(y)$ & $Pattern\quad c$ & $r'$ & $\delta$\\
\midrule
$E_{-1/2,-1/2}$ & $W^0$ & $0$  & $\mathbf{x}_{(-1,0)}$ & $0$  & $-1$\\
                & $W^1$ & $1$  & $\mathbf{x}_{(-1,0)}$ & $0$  & $-3$\\
                & $Z^0$ & $-1$ & $\mathbf{x}_0$        & $1$  & $+1$\\
                & $Z^0$ & $-1$ & $\mathbf{y}_0$        & $0$  & $0$\\
                & $Z^0$ & $-1$ & $\mathbf{z}_0$        & $-1$ & $-1$\\
\addlinespace
$E_{-1/2,+1/2}$ & $W^0$ & $0$  & $\mathbf{x}_0$        & $1$  & $+1$\\
                & $W^0$ & $0$  & $\mathbf{y}_0$        & $0$  & $0$\\
                & $W^0$ & $0$  & $\mathbf{z}_0$        & $-1$ & $-1$\\
                & $W^1$ & $1$  & $\mathbf{x}_0$        & $1$  & $-1$\\
                & $W^1$ & $1$  & $\mathbf{y}_0$        & $0$  & $-2$\\
                & $W^1$ & $1$  & $\mathbf{z}_0$        & $-1$ & $-3$\\
                & $Z^0$ & $-1$ & $\mathbf{x}_{(1,0)}$  & $0$  & $+1$\\
\addlinespace
$E_{+1/2,-1/2}$ & $W^0$ & $1$  & $\mathbf{x}_{(-1,0)}$ & $0$  & $-1$\\
                & $Z^0$ & $0$  & $\mathbf{x}_0$        & $1$  & $+1$\\
                & $Z^0$ & $0$  & $\mathbf{y}_0$        & $0$  & $0$\\
                & $Z^0$ & $0$  & $\mathbf{z}_0$        & $-1$ & $-1$\\
                & $Z^1$ & $-1$ & $\mathbf{x}_0$        & $1$  & $+1$\\
                & $Z^1$ & $-1$ & $\mathbf{y}_0$        & $0$  & $0$\\
                & $Z^1$ & $-1$ & $\mathbf{z}_0$        & $-1$ & $-1$\\
\addlinespace
$E_{+1/2,+1/2}$ & $W^0$ & $1$  & $\mathbf{x}_0$        & $1$  & $-1$\\
                & $W^0$ & $1$  & $\mathbf{y}_0$        & $0$  & $-2$\\
                & $W^0$ & $1$  & $\mathbf{z}_0$        & $-1$ & $-3$\\
                & $Z^0$ & $0$  & $\mathbf{x}_{(1,0)}$  & $0$  & $-1$\\
                & $Z^1$ & $-1$ & $\mathbf{x}_{(1,0)}$  & $0$  & $-1$\\
\bottomrule
\end{tabular*}
\caption{Contributions $C_{A_j(y)}+\delta$ to the resulting Alexander
grading $r'$. Here $\delta=\mathrm{gr}_{\mathbf{w}}(\text{Algebra weight})
+\mathrm{gr}_{\mathbf{w}}(c)+d(s,t)$.}
\label{tab:contrib}
\end{table}

Taking the maximum over all contributions to each $r'$ gives the recursion
\begin{equation}\label{eq:R}
\begin{aligned}
  C_1'&\le\max(C_{-1}+1,\ C_0+1,\ C_1-1),\\
  C_0'&\le\max(C_0,\ C_{-1}+1,\ C_1-1),\\
  C_{-1}'&\le\max(C_0-1,\ C_{-1}-1,\ C_1-3).
\end{aligned}
\end{equation}

\begin{lemma}\label{lem:stab}
For $r\in\{-1,0,1\}$, $m\ge0$, let
\[C_r^{(m)}:=\max\{\mathrm{gr}_{\mathbf w}(y):y\in\mathcal{CFL}(\Wh^{+,m}_{K_j}(L_n)),A_j(y)=r\}.\] Moreover, $C_r^{(0)}=C_r(L_n)$ and $G_0(L_n):=\max(C_0^{(0)},C_{-1}^{(0)}+1,C_1^{(0)}-1)$.
Let $C_B$ be the sublink maximal upper bound as above. Then for all $m\ge1$,
\[
  C_0^{(m)}\le\max(G_0(L_n),C_B+1),\quad
  C_1^{(m)}\le\max(G_0(L_n)+1,C_B+2),\quad
  C_{-1}^{(m)}\le\max(G_0(L_n),C_B+1).
\]
\end{lemma}

\begin{proof}
With $C_B$ a candidate in every maximum, the recursion \eqref{eq:R} is
\[
\begin{aligned}
  C_1^{(m)}&\le\max(C_{-1}^{(m-1)}+1,\ C_0^{(m-1)}+1,\ C_1^{(m-1)}-1,\ C_B),\\
  C_0^{(m)}&\le\max(C_0^{(m-1)},\ C_{-1}^{(m-1)}+1,\ C_1^{(m-1)}-1,\ C_B),\\
  C_{-1}^{(m)}&\le\max(C_0^{(m-1)}-1,\ C_{-1}^{(m-1)}-1,\ C_1^{(m-1)}-3,\ C_B).
\end{aligned}
\]
We write $M_0=\max(G_0,C_B+1)$, $M_1=\max(G_0+1,C_B+2)$, $M_{-1}=\max(G_0-1,C_B)$. We claim that $C_r^{(m)}\le M_r$ for every $m\ge1$ and $r\in\{-1,0,1\}$.

We first note that the following identities:
\[
\begin{aligned}
  M_{-1}+1&=\max(G_0-1,C_B)+1=\max(G_0,C_B+1)=M_0,\\
  M_0+1&=\max(G_0,C_B+1)+1=\max(G_0+1,C_B+2)=M_1.
\end{aligned}
\]
Moreover $M_1-3=\max(G_0-2,C_B-1)\le M_{-1}$ and $C_B\le M_{-1}\le M_0\le M_1$.

We prove the claim by induction on $m$. For $m=1$, substituting into \eqref{eq:R} and using
$G_0=\max(C_0^{(0)},C_{-1}^{(0)}+1,C_1^{(0)}-1)$ gives
\[
  C_0^{(1)}\le\max(G_0,C_B)\le M_0,\quad
  C_1^{(1)}\le\max(G_0+1,C_B)\le M_1,\quad
  C_{-1}^{(1)}\le\max(G_0-1,C_B)=M_{-1}.
\]

Now we assume $C_0^{(m)}\le M_0$, $C_1^{(m)}\le M_1$, and
$C_{-1}^{(m)}\le M_{-1}$. Because the maximum is monotone, substituting these bounds into the recursion gives
\[
  C_0^{(m+1)}\le\max\bigl(M_0,\ M_{-1}+1,\ M_1-1,\ C_B\bigr)=M_0.
\]
\[
  C_1^{(m+1)}\le\max\bigl(M_{-1}+1,\ M_0+1,\ M_1-1,\ C_B\bigr)
  =M_1,
\]
\[
  C_{-1}^{(m+1)}\le\max\bigl(M_0-1,\ M_{-1}-1,\ M_1-3,\ C_B\bigr)
  \le M_{-1}.
\]
Thus the bounds hold
at $m+1$, completing the induction.

Therefore $C_0^{(m)}\le M_0=\max(G_0,C_B+1)$, $C_1^{(m)}\le M_1=\max(G_0+1,C_B+2)$, and
$C_{-1}^{(m)}\le M_{-1}\le M_0=\max(G_0,C_B+1)$ for all $m\ge1$, as stated.

In particular, by Lemma~\ref{lem:lowslice}, we can conclude that\[
  C_a^{(j)}
  \le\max\{C_0,C_{-1}+1,C_1-1\}
\]
has a uniform upper bound $\max(G_0+1,C_B+2)$ independent of $m$ as well.
\end{proof}

Now we can obtain our uniform upper bound of Maslov grading for links. 

\begin{proof}[Proof of Theorem~\ref{thm:cflbound}]
We induct on the component number $n$ of link. The base case $n=1$ is Proposition~\ref{prop:knotbase}. Assume that for each $n-1$-components, boundary link $L_{n-1}$, with each component is iterated positive Whitehead double over the same non-trivial slice knot, there is a constant $P_{n-1}(L_{n-1})$, depending only on $L_{n-1}$ and independent of $m$, such that
\[
  max (gr(\mathcal{CFL}(\Wh^{+,m}(L_{n-1})))) \le\ P_{n-1}(L_{n-1})
  \qquad\text{for all }m\ge0 .
\]
We consider $L_n$ with $n$-components. By the truncation theorem~\ref{thm:linktrunc} and corollary~\ref{cor:g1n0N32}, $\mathcal{CFL}(\Wh^{+,m}(L_n))$ is homotopy equivalent to the finite window $\mathfrak{C}_0$,
and the grading bound of this section gives
\[
  \operatorname{max} gr (\mathcal{CFL}(\Wh^{+,m}_{K_j}(L_n)))
  \ \le\ \max_{b\in\mathfrak C_0}\operatorname{gr}(b).
\]

By inductive hypothesis $P(n-1)$ for all $m\ge0$,
\[
  \operatorname{max}gr(\mathcal{CFL}(L_n\setminus K_i))\le P_{n-1}(L_n\setminus K_i)\le C_B= \max\limits_{1 \le i \le n}(P_{n-1}(L_{n}\backslash K_i)).
\]

Therefore, after iterating $K_j$ $m$ times, the maximal grading of $E,F$ stabilizes to
\[\max\bigl(C_{-1}^{(m)},C_0^{(m)},C_1^{(m)}\bigr)\le\max\bigl(G_0(L_n)+1,\,C_B+2\bigr)
\]
by Lemma~\ref{lem:stab}. 
Now we obtain the following inequality by combining with lemma~\ref{lem:JMbound} and ~\ref{lem:Fbound}, 
\[
  \operatorname{max}gr(\mathcal{CFL}(\Wh^{+,m}_{K_j}(L_n)))
  \le \max\bigl(G_0(L_n)+1,\,C_B+2\bigr).
\]

For one component, we have the uniform upper bound as above. Now we repeat the argument inductively on the components. We have,
\[
  \operatorname{max}gr(\mathcal{CFL}(\Wh^{+,m}(L_n)))
  \le \max\bigl(G_0(L_n)+n,\,C_B+2n\bigr)
  \qquad\text{for all }m\ge0.
\]
Both $G_0(L_n)$ and $C_B(L_n)$ depend only on $L_n$. Therefore, setting $P_n(L_n)=\max\bigl(G_0(L_n)+n,\,C_B(L_n)+2n\bigr)$ establishes $P(n)$ for all $m\ge0$. We complete the induction.
\end{proof}

\begin{proof}[Proof of Theorem~\ref{thm:uniformbound}]
Now we consider $i> N$ in Lemma~\ref{lem:exhaustion}, where $Y_i=S^3_{\mathbf{0}}(\Wh^{i-N}(L))$. The link $\Wh^{i-N}(L)$ is a boundary link, with each component is an iterated Whitehead double of a non-trivial slice knot. Lemma~\ref{lem:utorsion} therefore gives
\[
  \max\mathrm{gr}\big(\HF^-_{\mathrm{red}}(Y_i,\mathfrak{s}|_{Y_i})\big)
  \le \max_{I}\ (\max\mathrm{gr}\big(\mathfrak{A}^-_{\mathrm{tor}}(\Wh^{+,i-N}(L_I),\mathbf{s}_I)\big)+d-|\epsilon|),
\]
where we used $(\Wh^{i-N}(L))_I:=\Wh^{i-N}(L_I)$ and $d=\frac{n}{2}$ by \cite[Theorem~10.2]{Zem23}.

For each non-empty subset $I$, the generalized link Floer complex $\mathfrak{A}^-(\Wh^{+,i-N}(L_I),\mathbf{s}_I)$ is the subquotient of $\mathcal{CFL}(\Wh^{+,i-N}(L_I))$ at Alexander grading
$\mathbf{s}_I$. Consequently
\[
  \max\mathrm{gr}\big(\mathfrak{A}^-_{\mathrm{tor}}(\Wh^{+,i-N}(L_I),\mathbf{s}_I)\big)
  \le \operatorname{max}gr(\mathcal{CFL}(\Wh^{+,i-N}(L_I)))\le P_{|I|}(L_I),
\]
by Theorem~\ref{thm:cflbound}.
Taking the maximum over the finitely many non-empty subsets $I$,
\[
  \max\mathrm{gr}\big(\HF^-_{\mathrm{red}}(Y_i,\mathfrak{s}|_{Y_i})\big)
  \le \max_{I} P_{|I|}(L_I)+\frac{n}{2} =: P_0,
\]
where $P_0$ only depends on $L$ and $n$. Finally, we fix a grading shift $[-\frac{n}{2}]$, so
\[
  \max\mathrm{gr}\big(\HF^-_{\mathrm{red}}(Y_i,\mathfrak{s}|_{Y_i})[-n/2]\big)
  \le P_0-\frac{n}{2}=:P,
\]
independent of $i$, as claimed.
\end{proof}

\section{Proofs of main theorems}\label{sec:proofs}

\begin{proof}[Proof of Theorem~\ref{thm:main1}]
Applying the grading admissible exhaustion of Lemma~\ref{lem:exhaustion}, we can define an absolute grading for $\mathrm{HE}(\mathcal{R}(K),\mathfrak{s})
=\varinjlim\HF^+_{\mathrm{red}}(Y_i)[-b_1(Y_i)/2]$ by Theorem~\ref{thm:absgrading}. Note that $\HF^+_{\mathrm{red}}(Y)\cong\HF^-_{\mathrm{red}}(Y)[1]$
by \cite[Proposition 4.8]{OS04b}. For fixing crawling Casson handle and non-trivial slice knot, Theorem~\ref{thm:uniformbound} shows that the Maslov grading of $\mathrm{HE}(\mathcal{R}(K),\mathfrak{s})$ has an upper bound $P(L)+1$.

By definition~\ref{def:crawling} (3), we can regard $\mathcal{R}(K)$ as $\mathcal{R}(\Wh^+(K),\mathit{CH}^{\mathrm{cr}}_{\ge2})$. Since $\mathit{CH}^{\mathrm{cr}}$ has an infinite positive chain, Proposition~\ref{prop:maxgrading} gives a nonzero element in $\mathrm{HE}$, while the standard $\R^4$ has $\mathrm{HE}=0$ \cite{Gad10}. Hence $\mathcal{R}(K)$ is exotic, proving (1).

For (2), we can choose the non-trivial slice knots inductively. Since we fixed the crawling Casson handle, $L$ only depends on the choice of non-trivial slice knot $K$ (we assume that we fix the slice disk for certain non-trivial slice knot). Thus we can write $P(L)$ above as $P(K)$ when we just consider different choices of the slice knots. For example, $K_n=T_{2,m_n}\#-T_{2,m_n}$ with $m_n\ge 3$ and $m_n$ odd, and $b(T_{2,m_n}\#-T_{2,m_n})=m_n-2$ \cite[Remark~6.2]{EHL26}. Now we assume that we have chosen $K_1,\dots,K_{n-1}$, we can choose $K_n$ as above since $m_n$ can be so large that $b(K_n)-3>\max\limits_{i<n}\bigl(P(K_i)+1\bigr)$.

For each $n$ and each $i<n$, $\mathrm{HE}(\mathcal{R}(K_n),\mathfrak{s})$ has a nonzero element larger than grading $b(K_n)-3>P(K_i)+1$ by Proposition~\ref{prop:maxgrading}, whereas $\mathrm{HE}(\mathcal{R}(K_i),\mathfrak{s})$ vanishes above $P(K_i)+1$. Hence there is no orientation-preserving diffeomorphism \(\mathcal R(K_i)\cong\mathcal R(K_n)\) for any \(i<n\).
\end{proof}

\begin{remark}
    It is possible to extend our argument to all positive Casson handles, which is an uncountable family. However, it needs a more precise calculation.
\end{remark}

\printbibliography
\end{document}